\documentclass{amsart} 
\usepackage{graphicx}

\usepackage{physics}

\usepackage{amsmath}
\usepackage{amssymb}
\usepackage{amsfonts}

\usepackage{mathtools}

\usepackage{amsthm}

\usepackage{mathrsfs}

\usepackage{mleftright}

\usepackage{bussproofs}
\usepackage{tikz}\usetikzlibrary{cd}
\usetikzlibrary{arrows.meta}

\usepackage{enumitem}

\usepackage{comment}

\usepackage{hyperref}

\mleftright

\newcommand{\defeq}{\mathrel{\mathop{:}}=}

\newcommand{\integers}{\mathbf{Z}}
\newcommand{\rational}{\mathbf{Q}}
\newcommand{\realnumber}{\mathbf{R}}
\newcommand{\complex}{\mathbf{C}}

\newcommand{\ff}{\mathbf{F}}

\newcommand{\projsp}{\mathbf{P}}

\newcommand{\Alt}{\mathfrak{A}}
\newcommand{\Sym}{\mathfrak{S}}

\newcommand{\leech}{\mathbf{L}}

\newcommand{\ointegers}{\mathcal{O}}

\DeclareMathOperator{\id}{id}
\DeclareMathOperator{\Ker}{Ker}
\DeclareMathOperator{\Imag}{Im}
\DeclareMathOperator{\Hom}{Hom}
\DeclareMathOperator{\Coker}{Coker}

\DeclareMathOperator{\Spec}{Spec}

\DeclareMathOperator{\Aut}{Aut}

\DeclareMathOperator{\PGL}{PGL}

\DeclareMathOperator{\Pic}{Pic}

\DeclareMathOperator{\cl}{cl}
\DeclareMathOperator{\NS}{NS}
\DeclareMathOperator{\disc}{disc}

\DeclareMathOperator{\length}{length}

\DeclareMathOperator{\ord}{ord}

\theoremstyle{definition}
\newtheorem{dfn}{Definition}[section]

\theoremstyle{plain}
\newtheorem{proposition}[dfn]{Proposition}
\newtheorem{lemma}[dfn]{Lemma}
\newtheorem{theorem}[dfn]{Theorem}
\newtheorem{corollary}[dfn]{Corollary}

\theoremstyle{remark}
\newtheorem{remark}[dfn]{Remark}
\newtheorem{example}[dfn]{Example}

\title{Classification of finite symplectic automorphism groups of $K3$ surfaces in characteristic $5$}
\author{HAYATO NUKUI}
\date{}
\begin{document}

\begin{abstract}
    For $K3$ surfaces in characteristic $5$, we classify the finite symplectic automorphism groups of order divisible by $5$ in terms of the height and Artin invariant of the surface.
\end{abstract}

\maketitle

\section{Introduction}

Let $k$ be an algebraically closed field of characteristic $p$. A \emph{$K3$ surface} is an algebraic surface with trivial canonical divisor and irregularity $0$, and an automorphism of a $K3$ surface $X$ is called \emph{symplectic} if it acts on $H^0(X, \Omega_X^2)$. We call a finite-order automorphism $g$ \emph{wild} if $p \mid \ord(g)$, and \emph{tame} otherwise. Similarly, we call a finite group $G$ \emph{wild} if $p \mid |G|$, and \emph{tame} otherwise.

Mukai has classified the finite groups that act faithfully and symplectically on complex $K3$ surfaces \cite{mukaiK3Mathieu1988}. Over an algebraically closed field of positive characteristic, the classification is known in tame case \cite{dolgachevkeumfinitesymplecticK3positive2009}, \cite{ohashischuettFiniteSymplecticAutomorphism2026}. Dolgachev--Keum \cite{dolgachevkeumK3Symplectic112009} give the classification of wild actions in characteristic $11$ and Wang--Zheng \cite{wangzhengFiniteSymplecticAutomorphism2026} do in characteristic $7$.

In this paper, we study wild actions in characteristic $5$. 
Write $\Aut_s(X)$ for the subgroup of symplectic automorphisms acting trivially on $X$.
Our main results are the following:

\begin{theorem}[Theorem~\ref{thm:clss}, Classification in the supersingular case]
Let $X$ be a supersingular $K3$ surface over an algebraically
closed field of characteristic $5$, and let $G$ be a finite
subgroup of $\Aut_s(X)$ whose order is divisible by $5$.
Then exactly one of the following holds. (For the notation of groups, see \cite{hoehnmason2902016}.)
\begin{enumerate}
    \item The coinvariant lattice $\NS(X)_G$ embeds primitively into the negative definite Leech lattice, and one of the following holds.
    \begin{enumerate}
        \item The surface $X$ has Artin invariant $1$, and $G$ is isomorphic to a subgroup of $U_3(5)$ or $\Alt_8$ whose order is divisible by $5$ \cite[Theorem~1.2\,(3) and Corollary~1.3]{ohashischuettFiniteSymplecticAutomorphism2026}.
        \item The surface $X$ has Artin invariant $2$, and $G$ is isomorphic to a subgroup of $5^{1+2}_+{:}4$ or $\Alt_{3,5}$ whose order is divisible by $5$.
        \item The surface $X$ has Artin invariant $3$, and $G$ is isomorphic to a subgroup of $\operatorname{Hol}(5)$ whose order is divisible by $5$.
        \item The surface $X$ has Artin invariant $4$, and $G\cong C_5$ or $D_{10}$.
    \end{enumerate}
    \item The lattice $\NS(X)_G$ does not primitively embed into the negative definite Leech lattice, the surface $X$ has Artin invariant $2$ or $3$, and $G\cong C_5$.
\end{enumerate}
Conversely, every case listed above occurs.
\end{theorem}

\begin{theorem}[Classification in the finite-height case]
Let $X$ be a $K3$ surface of finite height over an algebraically closed field of characteristic $5$, and let $G$ be a finite subgroup of $\Aut_s(X)$ whose order is divisible by $5$. Then exactly one of the following holds.
\begin{enumerate}
    \item Every element of order $5$ in $G$ has exactly two fixed points, the surface $X$ has height $1$, and $G$ is isomorphic to a subgroup of $M_{20}$ or $\Alt_6$ whose order is divisible by $5$.
    \item The fixed locus of elements of order $5$ in $G$ is a singular fiber of type $\mathrm{IV}$ of a genus-1 fibration on $X$, the surface $X$ has height $4$, and $G\cong C_5$ or $C_{15}$.
    \item The fixed locus of elements of order $5$ in $G$ is a singular fiber of type $\mathrm{III}^*$ of a genus-1 fibration on $X$, the surface $X$ has height $4$, and $G\cong C_5$ or $C_{10}$.
    \item Every element of order $5$ in $G$ fixes pointwise a curve of genus $2$, the surface $X$ has height $4$, and $G\cong C_5$ or $C_{10}$.
    \item Every element of order $5$ in $G$ fixes pointwise a curve of genus $2$, the surface $X$ has height $8$, and $G\cong C_5$.
\end{enumerate}
Conversely, every case listed above occurs.
\end{theorem}

This paper is organized as follows. 
In Section~\ref{sec:preliminaries}, we review standard facts on lattices. Section~\ref{sec:classificationoflattice} is devoted to the classification of negative definite unimodular $\integers[\zeta_5]$-lattices of rank $5$. In Section~\ref{section:heights}, we recall basic properties of N\'eron--Severi lattices and automorphisms of K3 surfaces, and investigate the induced action on cohomology. 
Finally, we treat the supersingular case in Section~\ref{sec:supersingular} and the finite-height case in Section~\ref{sec:finiteheight}.

\subsection*{Notations}
$\langle n\rangle$: the lattice generated by a vector of norm $n$.

$C_n$, $n$: cyclic group of order $n$.

$D_{2n}$: dihedral group of order $2n$.

$\Sym_n$: symmetric group of degree $n$.

$\Alt_n$: alternating group of degree $n$.

$\Alt_{n,m}\defeq\Sym_n\times\Sym_m\cap\Alt_{n+m}$.

$A{:}B$: semi-direct product of subgroups $A$ and $B$, where $A$ is normal.

$A.B$: a group $G$ with normal subgroup $A$ such that $G/A\cong B$.

$\left(\frac{\text{\textendash}}{p}\right)$: the Legendre symbol.

$\mathbf{F}_5$: the field with five elements.

$[g^*] = [\lambda_1,\ldots , \lambda_{22}]$ : the list of the eigenvalues of $g^*|H^2_{\mathrm{et}}(X,\rational_l)$ for $g\in\Aut(X)$ (cf.\cite{keumK3order2016}).

$\zeta_n$ : a primitive $n$-th root of unity.

$[\zeta_n : \phi(n)]\subset [g^*]$ : all primitive $n$-th roots of unity appear in $[g^*]$, where $\phi(n)$ indicates the number of them.

$[\lambda.r]\subset [g^*]$ : $\lambda$ repeats $r$ times in $[g^*]$.

$[(\zeta_n : \phi(n)).r]\subset [g^*]$ : the list $\zeta_n : \phi(n)$ repeats $r$ times in $[g^*]$.

$W=W(k)$: the ring of Witt vectors over $k$.

$K$: the field of fractions of $W$.

$\sigma$: the Frobenius automorphism of $W$.

\subsection*{Acknowledgements}
The author thanks Kohei Kikuta for valuable suggestions.

\subsection*{AI disclosure}
LLM-based AI tools were used in editing the text and exploring proof strategies and examples. All contents were verified and finalized by the author, who takes full responsibility.

\section{Preliminaries on lattices}\label{sec:preliminaries}

\subsection{Integral lattices}

We refer readers to \cite{nikulinINTEGRALSYMMETRICBILINEAR1980} for the basic theory of $\integers$- or $\integers_l$-lattices.

We use Conway-Sloane's notation for genera of lattices (see \cite[Ch. 15]{conwaysloanesphere1999}).

A \emph{lattice} is a free $\integers$-module of finite rank endowed with a nondegenerate symmetric bilinear form $b:\integers\times\integers\to\rational$. A lattice is called an \emph{integral} lattice if the image of the bilinear form is included in $\integers$.

Let $L$ be an integral even lattice. The bilinear form of $L$ induces canonical embeddings $L\subset L^\vee=\Hom(L,\integers)\subset L\otimes\rational$. The factor group $A_L=L^\vee/L$ is a finite abelian group of order $|d(L)|$ and is called the \emph{discriminant group} of $L$. We denote by $\ell(L)$ the minimal number of generators of $A_L$, and by $\ell_l(L)$ that of its Sylow $l$-subgroup for a prime $l$.

We extend $b$ to a $\rational$-valued bilinear form on $L^\vee$. It induces a symmetric bilinear form $A_L \times A_L \to \rational/\integers$ and a quadratic form $q_L\colon A_L \to \rational/2\integers$, called the \emph{discriminant quadratic form} of $L$. For a subgroup $A\subset A_L$, we denote by $A^\perp$ the subgroup of $A_L$ orthogonal to $A$ with respect to this bilinear form.

An isomorphism of $\integers$-modules between two lattices preserving the bilinear forms is called an \emph{isometry}. For an integral lattice $L$, we denote by $O(L)$ the group of isometries of $L$. Elements of $O(L)$ act naturally on the discriminant group $A_L$, and we denote by $\tilde{O}(L)$ the kernel of this action.

For a subgroup $G\subset O(L)$, we denote by $L^G$ the $G$-invariant sublattice of $L$ and by $L_G=(L^G)^\perp$ the \emph{coinvariant sublattice} of $L$.

For a subgroup $G\subset\tilde{O}(L)$, the \emph{saturation} of $G$ is the largest subgroup $\tilde{G}\subset\tilde{O}(L)$ containing $G$ such that $\rank L_G=\rank L_{\tilde{G}}$.

The \emph{Leech lattice} is the negative definite unimodular lattice of rank $24$ without a root.
A \emph{Leech pair} $(G,L)$ is a pair of an integral even lattice $L$ without a root and a subgroup $G\subset\tilde{O}(L)$. 

\begin{lemma}[\cite{zhengLemmaLeechlikeLattices2025} Lemma 1.1]
    Let $(G, S)$ be a Leech pair. If $\rank S + \ell(S)\leq 24$, then $S$ admits a primitive $G$-equivariant embedding into $\leech$, and the extended action of $G$ fixes the orthogonal complement of $S$ pointwise.
\end{lemma}

We first recall the following useful formula.

\begin{lemma}[\cite{wangzhengFiniteSymplecticAutomorphism2026} Lemma 2.3, See also \cite{brandhorstcattaneoPrimeOrderIsometries2023} Proposition 2.16]\label{lem:wangzheng}
    Let $L$ be an integral lattice.
    \begin{enumerate}
        \item If $C_p$ acts on $L$ with $L^{C_p}=0$ and acts trivially on $A_L$, then $A_L$ is annihilated by $p$ and
        \[
            \ell(A_L)\leq \frac{\rank L}{p-1}.
        \]
        \item Suppose that a finite group $G$ acts on an integral lattice $L$, that $L^G=0$ and that $G$ acts trivially on $A_L$. If $C_p\subset G$ is a Sylow $p$-subgroup, then
        \[
            \ell_p(A_L)\leq \frac{\rank L-\rank L^{C_p}}{p-1}.
        \]
    \end{enumerate}
\end{lemma}

The inequality in Lemma~\ref{lem:wangzheng} (2) is proved by showing there is an injection and a projection
\[
    A_L[p]\hookrightarrow S/(g-1)L \twoheadleftarrow S/(g-1)S,
\]
where $A_L[p]$ denotes the subgroup of $A_L$ consists of elements of order $p$, $g$ generates $C_p$ and $S=L_{C_p}$. So equality holds only if $(g-1)S=(g-1)L$.

When that is the case, for every $x\in L$ there is an element $y\in S$ such that $(g-1)x=(g-1)y$. Consequently, $g(x-y)=x-y$ and $x-y\in L^{C_p}$. This means that $L$ decomposes into the direct sum $L^{C_p}\oplus L_{C_p}$. 

\begin{corollary}\label{cor:elleq}
    Suppose that a finite group $G$ acts on an integral lattice $L$, that $L^G=0$ and that $G$ acts trivially on $A_L$. Let $C_p\subset G$ be a Sylow $p$-subgroup. Then equality
    \[
        \ell_p(A_L)= \frac{\rank L-\rank L^{C_p}}{p-1}
    \]
    implies $L=L^{C_p}\oplus L_{C_p}$.
\end{corollary}

\begin{lemma}\label{lem:pelem}
    Let $p$ be a prime, let $L$ be an integral lattice, and let $S\subset L$ be a primitive sublattice with orthogonal complement $T=S^\perp$. Denote by $A^{(p)}$ the Sylow $p$-subgroup of an abelian group $A$. If $A_S^{(p)}$ is $p$-elementary, then $(L/(S\oplus T))^{(p)}$ is $p$-elementary, $pA_L^{(p)}\cong pA_T^{(p)}$ and
    \[
        \ell_p(L)=\ell_p(S)+\ell_p(T)-2\ell_p(L/(S\oplus T)).
    \]
\end{lemma}
\begin{proof}
    Let $A_p=A_S^{(p)}\oplus A_T^{(p)}$ and $H_p=(L/(S\oplus T))\cap A_p$ as a subgroup of $A_S\oplus A_T$, so that $A_L^{(p)}\cong H_p^\perp/H_p$, where $H_p^{\perp}$ is the orthogonal complement of $H_p$ in $A_p$. Since $T$ is primitive in $L$, we have 
    \begin{equation}\label{eq:Hp}
        H_p\cap(0\oplus A_T^{(p)})=0.
    \end{equation}
    Hence the projection $\pi_S\colon H_p\to A_S^{(p)}$ is injective. This shows $H_p$ is $p$-elementary.

    Taking orthogonal complements of \eqref{eq:Hp} in $A_p$, we get $H_p^\perp+(A_S^{(p)}\oplus 0)=A_p$. Therefore the projection $\pi_T\colon H_p^\perp\to A_T^{(p)}$ is surjective. Since $pA_S^{(p)}=0$, we have $pH_p^\perp=0\oplus pA_T^{(p)}$, which intersects $H_p$ trivially. Hence 
    \[
        pA_L^{(p)}\cong p(H_p^\perp/H_p)\cong(pH_p^\perp)/(pH_p^\perp\cap H_p)\cong pA_T^{(p)}.
    \]
    
    Using $|B|/|pB|=p^{\ell_p(B)}$ for finite abelian $p$-groups and $|A_L^{(p)}|=|A_S^{(p)}||A_T^{(p)}|/|H_p|^2$, we obtain
    \[
        p^{\ell_p(L)}=\frac{|A_L^{(p)}|}{|pA_L^{(p)}|}=\frac{|A_M^{(p)}|}{|H_p|^2}\cdot\frac{|A_T^{(p)}|}{|pA_T^{(p)}|}=p^{\ell_p(S)+\ell_p(T)-2\ell_p(H_p)}. \qedhere
    \]
\end{proof}

\subsection{Hermitian lattices}\label{sec:Hermitian}

This subsection is based on Brandhorst--Cattaneo \cite[Section 2]{brandhorstcattaneoPrimeOrderIsometries2023}. 
For details and application for IRH manifolds, we refer to the paper.

\begin{dfn}
    Let $F$ be a totally real number field, $\ointegers_F$ be the ring of integers of $F$ and let $a\in F\setminus F^2$. Set $E = K[x]/(x^2- a)$ and let $\ointegers$ be the ring of integers of $E$. Denote by $\overline{\phantom{c}} : E \to E, [x]\mapsto [-x]$ the canonical involution. 
    
    A Hermitian $\ointegers$-lattice $(L,h)$ is a finitely generated free $\ointegers$-module $L$ equipped with a nondegenerate $R$-bilinear form $h:L\times L\to E$ which is $\ointegers$-linear in the first argument and satisfies $h(x, y) = \overline{h(y, x)}$ for all $x, y\in L$. 
\end{dfn}

We denote by
\[
    L^\#=(L,h)^\#= \{x\in L\otimes_\ointegers E \mid f(x, L)\subseteq \ointegers\}
\]
the dual lattice. If $L^\# = L$, we call $L$ \emph{unimodular}.

A Hermitian form $h$ is called \emph{negative definite} if, for $x\neq 0$, $h(x,x)$ is negative under every embedding of $E$ into $\complex$. 

The \emph{unitary group} of a Hermitian $\ointegers$-lattice $(L,h)$ is the group of automorphism group of $L$ with respect to $h$, and denoted by $U(L,h)$. We may abbreviate $(L,h)$ to $L$ if no confusion can arise.

\subsubsection{Cyclotomic extensions}

Let $p$ be an odd prime and $\zeta$ a fixed primitive $p$-th root of unity. Put $\pi=1-\zeta$.

We will treat the case in which $R=\integers$ and $E=\rational(\zeta)$. Let $\ointegers=\integers[\zeta]$.

If $(L, h)$ is a Hermitian $\ointegers$-lattice, define a binary form $b=\Tr_{E/\rational}\circ (\pi\bar\pi)^{-(p-3)/2} h$. Then $(L, b)$ is a lattice. Multiplication by $\zeta$ induces an isometry $g$ of $(L,b)$ lattice with trivial invariant lattice.

Conversely, if $(L, b)$ is a lattice and $g$ an isometry with trivial invariant lattice, then $\zeta\cdot x = g(x)$ defines a $\ointegers$-module structure on $L$ and 
\[
    h(x, y) = \frac{(\pi\overline{\pi})^{\frac{p-3}{2}}}{p}\sum_{i=0}^4b(x, g^i(y))\zeta^i\in E
\]
defines a Hermitian form. 

\begin{proposition}[\cite{brandhorstcattaneoPrimeOrderIsometries2023}, Proposition 2.3.]\label{prop:zzetalattice}
    The trace construction sets up an equivalence between the category of Hermitian $\ointegers$-lattices $(L, h)$ and the category consisting of pairs $((L, b), g)$, where $g\in O(L, b)$ is an isometry with trivial invariant lattice and morphisms are $g$-equivariant isometries.
\end{proposition}

The respective dual lattices $L^\vee=(L,b)^\vee$, $L^\#=(L,H)^\#$ satisfy the following relation
\begin{equation}\label{eq:lvee}
    L^\vee=\pi^{-1}L^\#.
\end{equation}

\begin{lemma}[\cite{brandhorstcattaneoPrimeOrderIsometries2023} Lemma 2.5]\label{lem:even}
    If $(L, h)$ is a hermitian lattice over a prime cyclotomic field such that its associated lattice $(L, b)$ is integral, then $(L, b)$ is even.
\end{lemma}

\begin{lemma}\label{lem:positive}
    Assume the situation above. Then, the Hermitian form $h$ is negative definite if and only if $b$ is negative definite. 
\end{lemma}
\begin{proof}

    Suppose that $b$ is negative definite and take an embedding $E\to\complex$, $\zeta\mapsto\zeta^i$, $i=1,\ldots,p-1$. By this embedding, we assume $L\otimes_\integers\complex$ is equipped with a Hermitian inner product, which is the extension of $b$. The endomorphism
    \[
        P_i=\frac{(\pi\overline{\pi})^{\frac{p-3}{2}}}{p}\sum_{k=0}^{p-1}\zeta^{-ki}g^k
    \]
    is the orthogonal projection onto the $\zeta^i$-eigenspace of $g$. Hence, for any $x\in L$, 
    \[
        0\geq b(P_ix,P_ix)=b(x,P_ix)=\frac{(\pi\overline{\pi})^{\frac{p-3}{2}}}{p}\sum_{k=0}^{p-1}b( x,\zeta^{-ki}g^kx)=\frac{(\pi\overline{\pi})^{\frac{p-3}{2}}}{p}\sum_{k=0}^{p-1}b(x,g^kx)\zeta^{ki}.
    \]
    The right side is the image of $h(x,x)$. If $h(x,x)=0$, then
    \[
        b(x,x)=\Tr_{E/\rational}   (\pi\bar\pi)^{-(p-3)/2}h(x,x)=0,
    \]
    which implies $x=0$. The converse is trivial.
\end{proof}


Assume that $(L,h)$ is unimodular of rank $m$. Then we have $\pi L^\vee=L$. In particular, $L=\pi L^\vee\subset L^\vee$, so $(L,b)$ is integral, and by Lemma~\ref{lem:even} it is even. Moreover, $\pi L^\vee=L$ implies that $g$ acts trivially on the discriminant group $A_L$. Multiplication by $\pi$ on $L^\vee\otimes\rational\cong E^m$ has determinant $N_{E/\rational}(\pi)^m=p^m$, and thus $|A_L|=[L^\vee:L]=[L^\vee:\pi L^\vee]=p^m$. By Lemma~\ref{lem:wangzheng}(1), every nonzero element of $A_L$ has order $p$, whence $A_L\cong (\integers/p\integers)^m$.

The converse also holds. More precisely, we have the following.
\begin{proposition}\label{prop:unim}
    The construction above induces a bijection between the isomorphism classes of unimodular negative definite Hermitian $\ointegers$-lattice of rank $m$ and those of  negative definite even integral lattice of rank $4m$ with discriminant group $(\integers/5\integers)^m$ equipped with an isometry of order $5$ fixing no nonzero vector and acting trivially on the discriminant group.
\end{proposition}

\section{The unique lattice of rank $20$}\label{sec:classificationoflattice}

\subsection{Notation}
Let $A_4=\{z\in\integers^5:\sum_i z_i=0\}$, with indices in $\ff_5$, be the negative definite root lattice of type $A_4$ and let
\[
\gamma=\frac{1}{5}(4,-1,-1,-1,-1)\in A_4^\vee,\qquad \rho=(-2,-1,0,1,2)\in A_4
\]
and denote by $c$ the automorphism $(z_0,\ldots,z_3,z_4)\mapsto (z_1,\ldots,z_4,z_0)$ of order $5$. The group $A_4^\vee/A_4\cong\integers/5\integers$ is generated by the class of $\gamma$. We write $\cl(z)\in A_{A_4}$ for the class of $z\in A_4^\vee$. 
The maximal norm in a class is $-4/5$ for $\pm \cl(\gamma)$ and $-6/5$ for $\pm 2\cl(\gamma)$. Recall that $O(A_4)=\{\pm 1\}\times\Sym_5$.

\subsection{The lattice $N$}\label{subsec:Ndefinition}
Let $\bar\gamma=(\gamma,\ldots,\gamma),\bar\rho=(\rho,\ldots,\rho)\in A_4^5$, and let
\[
M=A_4^5+\integers\bar\gamma,\qquad
N=\{x\in M\mid\langle x,\bar\rho\rangle\equiv 0 \pmod 5\},
\]
and $\tau=(c,c,c,c,c)$. An element $x=(x_1,\dots,x_5)$ of $M$ has all $\cl(x_b)$ equal.

The following proposition is easy to verify.

\begin{proposition}\label{prop:existence}
The lattice $N$ is even of rank $20$, has no roots,
$N^\vee=M^\vee+\integers\cdot\bar\rho/5$, $A_N\cong(\integers/5\integers)^5$ and its genus is $5^{+5}$. The map $\tau$ preserves $N$ has order $5$, fixes no nonzero vector and acts trivially on $A_N$.
Moreover $\bar\gamma\in N$, since $\langle \bar\gamma,\bar\rho\rangle=10$.
\end{proposition}

\subsection{Automorphisms of $N$}

We have $N\subset M\subset M^\vee\subset N^\vee$. Let $I=M/N$, an isotropic line in $A_N = N^\vee/N$. Its orthogonal $I^\perp$ coincides with $M^\vee/N$.

For each subgroup $p\subset A_N$ of order $5$, let $n(p)$ count the norm $2$ vectors of $N^\vee$ whose classes lie in $p$. We show that $n(I)=100$, while $n(p)\leq 20$ for $p\neq I$.

\begin{lemma}\label{lem:Mdual}
The vectors of norm $2$ in $M^\vee$ are the $100$ roots of $A_4^5$. In particular, they lie in $M\setminus N$. Consequently $n(I)=100$ and $n(p)=0$ for $p$ satisfying $p\subset I^\perp$ and $p\neq I$.
\end{lemma}
\begin{proof}
    We have $M^\vee=\{y\in(A_4^\vee)^5:\sum_b\cl(y_b)=0\}$. Hence, for a vector $y\in M^\vee$, the number of blocks with $\cl(y_b)\neq 0$ is not $1$. If there are at least $3$ of them, then $y^2\leq -12/5$. If exactly $2$ blocks are nonzero, the two classes are $\pm r\cl(\gamma)\in A_{A_4}$ with $r\neq 0$, and $y^2\equiv -8r^2/5\pmod 2$, so $y^2\ne 2$. Hence a vector of norm $2$ lies in $A_4^5$. Such a root lies in $M\setminus N$.
\end{proof}

\begin{lemma}
    A class $a\in A_N\setminus I^\perp$ has at most $5$ norm $2$ vectors. As a consequence, $n(p)\leq 4\cdot5=20$ for $p\neq I$.
\end{lemma}
\begin{proof}
    Take a vector $y\in a$. Then $y= t\bar\rho/5+v$ for some $t\neq 0$ and $v\in M^\vee$. Note that $t$ depends only on $a$. Since $M^\vee\subset (A_4^\vee)^5$, each vector $v_b$ is in the form $s_b\gamma/5$ for some $s_b$. Then, 
    \[
        5y_b=t\rho+5v_b=t\rho+s_b\gamma\equiv t\rho+s_b(1,1,1,1,1) \pmod 5.
    \]
    This shows its five entries represent all residues modulo $5$. Hence $(5y_b)^2\leq 0-1-4-4-1=-10$ and
    \[
        y^2=\frac{1}{25}\sum_{b=0}^4(5y_b)^2\leq -2.
    \]
    If $y^2 = -2$, then the entries of each $5y_b$ are $0, \pm 1, \pm 2$. Let $w_t\in A_4$ be the vector with such entries that satisfies $w_t\equiv t\rho\pmod 5$. Since $c^jw_t=w_t-tj(1,\ldots,1)$, There exists $j_b$ such that $5y_b=c^{j_b}w_t$ for each $b$.
    
    Let $y'$ be another vector with $(y')^2=-2$ in $a$, with exponents $j'_b$. Then $y'-y\in N\subset M$ and $\cl((y'-y)_b)$ does not depend on $b$. We also have
    \[
        \cl((y'-y)_b)=\cl\left(\frac{c^{j'_b}w_t-c^{j_b}w_t}{5}\right)=t(j'_b-j_b)\cl(\gamma).
    \]
    This implies $j'_b-j_b$ is independent of $b$. Therefore  $y'$ is in the orbit of $y$ under the action of $\tau$.
\end{proof}

Since an automorphism of $N$ preserves the count $n$, we have the following:
\begin{proposition}\label{prop:gM}
    Every $g\in O(N)$ preserves $I$, and hence fixes $M$. 
\end{proposition}

\begin{theorem}\label{thm:Oplus}
$\tilde{O}(N)$ is cyclic of order $5$ generated by $\tau$.
\end{theorem}

\begin{proof}
Let $g\in O(N)$. By Proposition~\ref{prop:gM}, $g$ preserves $M$, in particular its root lattice $A_4^5$. Therefore $g=(\varepsilon_b\pi_b)\circ\sigma$, where $\sigma\in\Sym_5$ permutes the blocks, $\varepsilon_b=\pm 1$ and $\pi_b\in\Sym_5$ is a permutation inside the blocks. 

$\bar\gamma\in M$ maps to an element in $M$. This implies that all $\varepsilon_b$ take the same value $\varepsilon$. 

We recall that
\[
    A_M=M^\vee/M\cong \left\{v\in (A_{A_4})^5\mid \sum v_b=0\right\}/\langle [\bar\gamma]\rangle.
\]
$g$ acts on $A_M$ by $v\mapsto \epsilon\sigma v$ since permutations on each block act trivially on $A_{A_4}$. 

Suppose moreover $g\in \tilde{O}(N)$ and let $v=\delta_a-\delta_b$. Since $g$ fixes $A_M$, the difference $g(v)-v$ must be a multiple of $[\bar\gamma]$. Since it can have at most four nonzero entries, it is $0$. This means 
\[
    \varepsilon(\delta_{\sigma a}-\delta_{\sigma b})=\delta_a-\delta_b
\]
holds for all $a\neq b$. If $\varepsilon=-1$, $\sigma$ would swap every pair of indices, which is impossible. So $\varepsilon=1$ and $\sigma=\id$.

Now we have $g=(\pi_b)$. Let $y_0=\bar\rho/5\in N$. Since $g(y_0)-y_0\in N\subset(A_4^\vee)^5$, each block $(\pi_b\rho-\rho)/5$ lies in $A_4^\vee$. This forces $\pi_b\rho\equiv\rho+\mathrm{const}\cdot(1,1,1,1,1)\pmod 5$. Since $\rho=(-2,-1,0,1,2)$ is consecutive, this gives $\pi_b=c^{\nu_b}$ for some $\nu_b$.

The block $b$ of $gy_0-y_0$ has class $-\nu_b\gamma$ mod $A_4$. It lies in $N\subset M$, and all block classes of a vector in $M$ are equal. So all $\nu_b$ are equal to one value $\nu$, and therefore $g=\tau^\nu$.
\end{proof}

Let $G$ be a subgroup of $\Sym_5^5$ consisting of tuples $(\pi_0,\ldots,\pi_4)$ that satisfy
\[
    \pi_b(i)=\mu i+\nu_b, \qquad \mu\in\mathbf{F}_5^\times, \qquad \nu_b\in\mathbf{F}_5,\qquad \sum_b\nu_b\equiv 0.
\]

\begin{theorem}\label{thm:ONstructure}
    $O(N)\cong \langle \pm 1\rangle\times (G\rtimes\Sym_5)$. In particular, $|O(N)|=600000$. 
\end{theorem}
\begin{proof}
    It is easy to see that $ \langle \pm 1\rangle\times (G\rtimes\Sym_5)\subset O(N)$.

Take $g\in O(N)$. As in the proof of Theorem~\ref{thm:Oplus} We can write $g=\varepsilon(\pi_b)\circ\sigma$, where $\sigma\in\Sym_5$ permutes the blocks, $\varepsilon=\pm 1$ and $\pi_b\in\Sym_5$.

By Theorem~\ref{thm:Oplus} $g\tau=\tau^\mu g$ for some $\mu$. The left side is $\varepsilon(\pi_bc)\circ\sigma$ and the right side is $\varepsilon(c^\mu\pi_b)\circ\sigma$. This gives 
\begin{equation}\label{eq:pib}
    \pi_bc=c^\mu\pi_b\qquad\text{ for all }b.
\end{equation}
Hence $\pi_b$ is contained in the normalizer of $c$. We have the following description of the group:
\[
    N_{\Sym_5}(c)=\{\pi\in\Sym_5\mid \pi(i)=m i+n \text{ for some }m,n\}.
\] 
Equation \eqref{eq:pib} implies $\pi_b(i)=\mu i+\nu_b$ for some $\nu_b$. 

It follows from $g(\bar\gamma)\in N$ that $\langle\bar\rho,g(\bar\gamma)\rangle\equiv 0\pmod 5$. Thus
\[
    0\equiv \langle\bar\rho,g(\bar\gamma)\rangle=\varepsilon\sum_b \langle\pi_b(\gamma),\rho\rangle\equiv\varepsilon\sum_b\nu_b.
\]
This shows $g\in \langle \pm 1\rangle\times (G\rtimes\Sym_5)$
\end{proof}

\begin{lemma}\label{lem:stabI}
    The image of the natural action $O(N)\to O(A_N)$ is $\{h\in O(A_N)\mid h(I)=I\}$. 
\end{lemma}
\begin{proof}
    By Proposition~\ref{prop:gM}, it is enough to show they have the same order.

    The order of $\Imag(O(N)\to O(A_N))$ is $600000/5=120000$.

    The group $\{h\in O(A_N)\mid h(I)=I\}$ is the stabilizer subgroup of an isotropic line. Since there are $(2\cdot 2^2\cdot 10+6\cdot 2^4\cdot 5+2\cdot 2^5)/(5-1)=(5^4-1)/(5-1)$ isotropic lines, the order is 
    \[
        \frac{|O(A_N)|}{(5^4-1)/(5-1)}=\frac{2\cdot 5^4(5^2-1)(5^4-1)}{(5^4-1)/(5-1)}=120000
    \]
    by Witt's extension theorem. 
\end{proof}

\begin{proposition}\label{thm:orbit}
    Under the action of $O(N)$, there is exactly two orbits of vectors with $q_N=8/5$. One is in $I^\perp$, and the other is outside of $I^\perp$.
\end{proposition}
\begin{proof}
    Since $I^\perp/I$ is a nondegenerate quadric space of dimension three, there is a vector $v_0\in I^\perp$ with $q_N=8/5$. Adding $\bar\rho/5$, we obtain such a vector $v_1$ outside $I^\perp$. 

    Take such a vector $v$ and let $u$ be a generator of $I$. There are two possibilities for isomorphic class of subspace generated by $I$ and $v$ according to $b(u,v)=0$ or $\neq 0$.

    By Witt's extension theorem there is an isometry of $A_N$ sending $v$ to $v_i$ and preserving $I$. Lemma~\ref{lem:stabI} shows that it is derived from an isometry of $N$.
\end{proof}

\subsection{Uniqueness}

Let $\ointegers=\integers[\zeta_5]$, $E=\rational(\zeta_5)$ and $F=\rational(\sqrt{5})$. Put $\pi=1-\zeta_5$.

We will prove the following.
\begin{theorem}\label{thm:unique20}
    Up to isometry, there is exactly one even negative definite lattice of rank $20$ and genus $5^{+5}$ with no roots and an automorphism $g$ of order $5$ that fixes no nonzero vector and acts trivially on the discriminant group. The pair $(\mathrm{lattice}, g)$ is also unique.
\end{theorem}

Let $(L,b)$ be a negative definite even integral lattice of rank $4m$ with an automorphism $g$ of order $5$ that satisfies $L^{\langle g\rangle}=0$ and assume $A_L\cong (\integers/5\integers)^m$. By Proposition~\ref{prop:unim}, the bilinear form
\[
    h(x, y) = \frac{\pi\bar\pi}{5}\sum_{i=0}^4b(x, g^i(y))\zeta_5^i
\]
defines a negative definite unimodular $\ointegers$-lattice structure on $L$. As an $\ointegers$-lattice, $L$ has rank $m$.

Henceforth we assume $L$ is equipped with the Hermitian form $h$.

\begin{lemma}\label{lem:rank1}
    If $\rank_{\mathcal{O}} L=1$, then the pair $(L,g)$ is isomorphic to the root lattice $A_4$ with the automorphism $(a_i)\mapsto (a_{i+1})$. In particular, we have $U(L)\cong C_{10}$.
\end{lemma}
\begin{proof}
    Suppose that $\rank_{\mathcal{O}} L=1$ and take a generator $x\in L$. Since $L$ is unimodular of rank $1$, $h(x,x)$ is a unit, and by Lemma~\ref{lem:positive}, $h$ is negative definite. Hence, $h(x,x)=-\phi^{2j}$ for some $j$, where $\phi$ is the golden ratio $(1+\sqrt{5})/2$. Replacing $x$ by $\phi^{-j}x$, We obtain $L=\langle -1\rangle$. It is obvious that the root lattice $A_4$ with the automorphism $f\colon (a_i)\mapsto (a_{i+1})$ is a model of it.

    The unitary group $U(\langle -1\rangle)$ consists of roots of unity in $\mathcal{O}$, and therefore it is cyclic of order $10$.
\end{proof}

\begin{lemma}\label{lem:roots}
    The lattice $(L, h)$ decomposes $\langle -1\rangle^i\perp Y$ for some $i$ and $(Y, b|_{Y\times Y})$ is rootless and $(Y,h|_{Y\times Y})$ is unimodular. Moreover, we have
    \begin{equation}\label{eq:decomp}
        |U(L)|=10^i\,i!\,|U(Y)|.
    \end{equation}
\end{lemma}
\begin{proof}
    Suppose the lattice $(L,b)$ has a root $x$. For $j\neq 0$ we have $g^jx\neq\pm x$. So $u=b(x,gx)$ and $v=b(x,g^2x)$ lie in $\{0,\pm 1\}$. Pairing $x$ with $\sum g^jx=0$ gives $-2+2u+2v=0$. Hence $\{u,v\}=\{0,1\}$.

Therefore, the $g^jx$ form an $\tilde A_4$ diagram, and $Q=\mathcal Ox\cong A_4$. The action of $g$ on $Q^\vee/Q\cong\integers/5\integers$ is trivial, because $\mathrm{Aut}(\integers/5\integers)$ has order $4$. Hence $Q$ is unimodular, and $L$ decomposes $Q\oplus Q^\perp$.

By induction, $L$ decomposes $\langle -1\rangle^i\perp Y$ for some $i$ and $Y$ rootless as a lattice and unimodular as a Hermitian $\ointegers$-lattice. Since $Y$ is even and norms of elements in $Y\setminus\{0\}$ is at most $-4$, all roots lie in $\langle -1\rangle^i$, and they span it. Thus $i$ and $Y$ are determined by $L$, and $|U(L)|=10^i\,i!\,|U(Y)|$.
\end{proof}

\subsubsection{Mass formula}

Let $T_n=\sum 1/|U(L)|$. Here, $L$ runs through all isometry classes of negative definite unimodular Hermitian lattices of rank $n$.

Following Terakado--Yu \cite{terakadoyuMassFormulas2022}, let $\chi=\chi_E$ be the Dirichlet character corresponding to $E/F$. For a finite place $v$ of $F$, we have $\chi(v)=1$, $-1$, or $0$ according as $v$ splits, is inert, or ramifies in $E$. We use the convention that $\chi^j$ is the trivial character if $j$ is even, and $\chi^j=\chi$ if $j$ is odd. Let $L_F (s,\chi^j)$ be the $L$-series over $F$. In particular, $L_F(s,\chi^j)=\zeta_F(s)$ for even $j$.

In our case, the mass formula \cite[Theorem 2.3.4]{terakadoyuMassFormulas2022} reads as follows:
\[
    T_n=4^{-n}\kappa_n\prod_{j=1}^{n}L_F(1-j,\chi^j),
\]
where $\kappa_n=1$ for odd $n$ and $5^{n/2}+1$ for even $n$.

\begin{lemma}
    The values of $L_F(1-j,\chi^j)$ are as follows:
\begin{center}
    \begin{tabular}{c|ccccc}
        $j$ & $1$ & $2$ & $3$ & $4$ & $5$ \\
        \hline
        $L_F(1-j,\chi^j)$&$\dfrac{2}{5}$&$\dfrac{1}{30}$&$\dfrac{4}{5}$& $\dfrac{1}{60}$&$\dfrac{1172}{25}$
    \end{tabular}
\end{center}
\end{lemma}
\begin{proof}
Suppose $j$ is odd. Here $\chi^j=\chi$. Let $\psi$ be the Dirichlet character modulo $5$ with $\psi(2)=i$ and $\chi_5$ be the Legendre symbol. By \cite[Theorem 4.3]{washingtonIntroductionCyclotomicFields1997} we obtain 
\begin{align*}
    \zeta_E(s)&=\zeta_F(s)L_F(s,\chi), \\
    \zeta_E(s)&=\zeta(s)L(s,\chi_5)L(s,\psi)L(s,\bar\psi), \\
    \zeta_F(s)&=\zeta(s)L(s,\chi_5).
\end{align*}

Hence,
\[
    L_F(s,\chi)=\zeta_E(s)/\zeta_F(s)=L(s,\psi)L(s,\bar\psi).
\]
Since $L(1-j,\psi)=-B_{j,\psi}/j$ \cite[Theorem 4.2]{washingtonIntroductionCyclotomicFields1997}, we get
$L_F(1-j,\chi)=|B_{j,\psi}/j|^2$. Moreover, with $B_j(x)$ the Bernoulli polynomial,
\[
B_{j,\psi}=5^{j-1}\sum_{a=1}^4\psi(a)B_j\left(\frac{a}{5}\right)
=2\cdot 5^{j-1}\left(B_j\left(\frac{1}{5}\right)+i B_j\left(\frac{2}{5}\right)\right)
\]
for $j$ odd \cite[Proposition 4.1]{washingtonIntroductionCyclotomicFields1997}, because $\psi(5-a)=-\psi(a)$ and $B_j(1-x)=-B_j(x)$. This gives the following values.
\begin{center}
    \begin{tabular}{ccccc}
        \hline
        $j$ & $B_j(1/5)$ & $B_j(2/5)$ & $B_{j,\psi}$   & $L_F(1-j,\chi)$\\
        \hline
        $1$ & $-3/10$    & $-1/10$    & $-(3+i)/5$     & $2/5$\\
        $3$ & $6/125$    & $3/125$    & $(12+6i)/5$    & $4/5$\\
        $5$ & $-74/3125$ & $-43/3125$ & $-(148+86i)/5$ & $1172/25$\\
        \hline
    \end{tabular}
\end{center}

For even $j$, we have
\[
    L_F(1-j,\chi^j)=\zeta_F(1-j)=\zeta(1-j)L(1-j,\chi_5),
\]
and $L(1-j,\chi_5)=-B_{j,\chi_5}/j$. One finds $B_{2,\chi_5}=4/5$ and $B_{4,\chi_5}=-8$. With $\zeta(-1)=-1/12$ and $\zeta(-3)=1/120$, this gives
\begin{gather*}
    \zeta_F(-1)=\left(-\frac{1}{12}\right)\left(-\frac{2}{5}\right)=\frac{1}{30},\\
    \zeta_F(-3)=\frac{1}{120}\cdot 2=\frac{1}{60}. \qedhere
\end{gather*}
\end{proof}

We can now compute the value of $T_n$:
\begin{center}
    \begin{tabular}{c|ccccc}
        $n$ & $1$ & $2$ & $3$ & $4$ & $5$ \\
        \hline
        $T_n$&$\dfrac{1}{10}$&$\dfrac{1}{200}$&$\dfrac{1}{6000}$& $\dfrac{13}{720000}$&$\dfrac{293}{36000000}$
    \end{tabular}
\end{center}

Let $R_n=\sum_Y 1/|U(Y)|$, the sum over the classes of \emph{rootless} negative definite unimodular Hermitian lattices of rank $n$, and we set $R_0=1$ for convenience.

\begin{proposition}\label{prop:R}
$R_1=R_2=R_3=0$, $R_4=1/72000$ and $R_5=1/150000$.
\end{proposition}

\begin{proof}
By equation \eqref{eq:decomp},
\[
T_n=\sum_{j=0}^{n}\frac{R_{n-j}}{10^jj!}.
\]
For $n=1,2,3$ the term with $j=n$ is $1/10$, $1/200$ and $1/6000$, respectively and it equals $T_n$. Solving successively, one has $R_1=R_2=R_3=0$. For $n=4$,
\[
    R_4=T_4-\frac{1}{10^4\cdot 4!}=\frac{13}{720000}-\frac{3}{720000}=\frac1{72000}.
\]
For $n=5$,
\[
    R_5=T_5-\frac{R_4}{10}-\frac{1}{10^5\cdot5!}=\frac{293-50-3}{36000000}=\frac1{150000}. \qedhere
\]
\end{proof}

\begin{proposition}\label{prop:UN}
    Let $N$ be the lattice defined in \ref{subsec:Ndefinition}. Then $|U(N)|= 150000$.
\end{proposition}
\begin{proof}
    The unitary group $U(N)$ is the centralizer of $\tau$ in $O(N)$. Among  $O(N)=\{\pm1\}\times(G\rtimes \Sym_5)$ (Theorem~\ref{thm:ONstructure}), The elements with $\mu=1$ are exactly those commuting with $\tau$, which gives $|U(N)|=|O(N)|/4=150000$.
\end{proof}

\begin{proof}[proof of Theorem \ref{thm:unique20}.]
Since $N$ is one of the terms in $R_5$, we obtain
\[
    \frac{1}{150000}=R_5\ge\frac{1}{|U(N)|}=\frac{1}{150000}. 
\]
Clearly the inequality is equality. Therefore $N$ is the only rootless negative definite even unimodular Hermitian lattice of rank $5$. The claim now follows from Theorem~\ref{prop:unim}.
\end{proof}

\begin{remark}
    There is also a unique positive definite unimodular Hermitian $\ointegers$-lattice of rank $4$ without roots, and its underlying integral lattice is isomorphic to No.~20 in the list of H\"ohn and Mason \cite{hoehnmason2902016}. In fact, Griess and Lam \cite{griesslam2011338} proves a stronger result: up to isomorphism, there is a unique even positive definite rootless lattice of rank $16$ with discriminant $5^4$.
\end{remark}

\section{Height, the N\'eron--Severi lattice and automorphisms of K3 surfaces}\label{section:heights}

Let $X$ be a smooth projective $K3$ surface over an algebraically closed field $k$ of characteristic $p$.  We write $\rho$ for its Picard number, i.e., the rank of the N\'eron--Severi lattice $\NS(X)$, and $h$ for the height of its formal Brauer group. 

Let $W=W(k)$ be the ring of Witt vectors of $k$ and $K$ be its field of fractions. For a $K3$ surface with $h<\infty$, the slopes of $H^2_{\mathrm{cris}}(X/W)\otimes_WK$ are $1-1/h$, $1$ and $1+1/h$, with multiplicities $h$, $22-h$ and $h$, respectively. The slope less than one part is the rational Dieudonn\'e module of the formal Brauer group. Since $\NS(X)$ primitively embeds into $H^2_{\mathrm{cris}}(X/W)$ and divisor classes have slope $1$, we have $\rho\leq 22-h$. $K3$ surfaces with $h=1$ are called \emph{ordinary}. In characteristic $5$, $h=\infty$ if and only if $\rho(X)=22$. Such a $K3$ surface is called \emph{supersingular}.

\begin{lemma}\label{lem:H2flunimodular}
    Let $X$ be a $K3$ surface over an algebraically closed field $k$ of characteristic $p>0$. If $X$ has finite height, then $H^2_{\mathrm{fl}}(X,\integers_p(1))$ is a unimodular $\integers_p$-lattice under cup product. 
\end{lemma}
\begin{proof}
    Because $X$ is of finite height, the slope-$1$ part $H_1$ of $H^2_{\mathrm{cris}}(X/W)$ is an orthogonal direct summand \cite[Remark 1.5]{Ogus1983}, and hence a unimodular $W$-lattice. 

    All Hodge slopes of $H_1$ equal $1$, so $p^{-1}\varphi$ is a $\sigma$-linear bijection of $H_1$. As $k$ is algebraically closed, it follows that $H_1^{\varphi=p}\otimes_{\integers_p}W\cong H_1$. Moreover, the $d\log$ map identifies $H^2_{\mathrm{fl}}(X,\integers_p(1))$ with $H_1^{\varphi=p}$ \cite[II.7.2]{illusieComplexeRhamWittCohomologie1979}, compatibly with cup products and trace maps. Hence $H^2_{\mathrm{fl}}(X,\integers_p(1))$ is a unimodular $\integers_p$-lattice. 
\end{proof}

Let $X$ be a supersingular $K3$ surface over an algebraically closed field of characteristic $5$. Its N\'eron--Severi lattice has signature $(1, 21)$ and discriminant group $A_{\NS(X)}\cong (\integers/5\integers)^{2\sigma}$ with discriminant form $5^{-2\sigma}$, where $1\leq\sigma\leq 10$ is the Artin invariant \cite{rudakovshafarevichSurfacesTypeK31983}. Such a lattice is unique up to isomorphism and we write $N_{5,\sigma}$ for this lattice.

The following lemma is useful in classification.
\begin{lemma}[\cite{wangzhengFiniteGroupsSymplectic2025} Lemma 3.7]
    Let $X$ be a supersingular $K3$ surface and $G\subset \Aut_s(X)$ a finite subgroup. Then $(G, \NS(X)_G)$ is a Leech pair.
\end{lemma}

We will show the existence of group actions using the following adapted form of Ogus's crystalline Torelli theorem.
\begin{theorem}[\cite{ohashischuettFiniteSymplecticAutomorphism2026} Theorem 3.2]\label{thm:crystallineTorelli}
    Let $N$ be a lattice which is isomorphic to the N\'eron--Severi lattice of a supersingular $K3$ surface of Artin invariant $\sigma$ in characteristic $p>3$. Suppose we have a finite group $G$ acting faithfully on $N$ with the following properties:
    \begin{enumerate}
        \item the coinvariant lattice $N_G$ is negative definite and contains no vectors of norm $(-2)$.
        \item $G$ acts trivially on the discriminant group $N^\vee/N$.
    \end{enumerate}
    Then, there exists a supersingular $K3$ surface $X$ and an isometry $N\cong \NS(X)$ such that the induced action of $G$ on $\NS(X)$ is realized geometrically as a group of symplectic automorphisms of $X$.
\end{theorem}

\subsection{automorphisms}

Tame symplectic automorphisms of a $K3$ surface behave like those over $\complex$. 

\begin{proposition}[\cite{dolgachevkeumfinitesymplecticK3positive2009} Theorem 3.3 and Proposition 4.1]
    A tame symplectic automorphism $h$ of a $K3$ surface has finitely many fixed points, the number of fixed points $f (h)$ depends only on the order of $h$ and the list of possible pairs $(\ord(h), f (h))$ is the same as in the complex case: 
    \[
        (ord(h), f (h)) = (2, 8), (3, 6), (4, 4), (6, 2), (7, 3), (8, 2).
    \]
\end{proposition}

\begin{theorem}[\cite{keumK3order2016} Lemma 2.6]
    Let $h$ be a tame symplectic automorphism of a $K3$ surface $X$. Then $h^*|H^2_{\mathrm{et}}(X, \rational_l)$ has eigenvalues
    \begin{align*}
        \ord(h) &= 2 : [h^*] = [1, 1.13, -1.8]\\
        \ord(h) &= 3 : [h^*] = [1, 1.9, (\zeta_3 : 2).6]\\
        \ord(h) &= 4 : [h^*] = [1, 1.7, (\zeta_4 : 2).4, -1.6]\\
        \ord(h) &= 6 : [h^*] = [1, 1.5, (\zeta_3 : 2).4, (\zeta_6 : 2).2, -1.4]\\
        \ord(h) &= 7 : [h^*] = [1, 1.3, (\zeta_7 : 6).3]\\
        \ord(h) &= 8 : [h^*] = [1, 1.3, (\zeta_8 : 4).2, (\zeta_4 : 2).3, -1.4]
    \end{align*}
    where the first eigenvalue corresponds to an invariant ample divisor.
\end{theorem}

\begin{proposition}[3.7.3 \cite{illusieComplexeRhamWittCohomologie1979}] 
    Let $g$ be an automorphism of a projective variety $X$ over an algebraically closed field $k$ of characteristic $p > 0$. Let $l$ be a prime $\neq p$. Then the following hold true.
    \begin{enumerate}
        \item The characteristic polynomial of $g^*|H^j_{\mathrm{et}}(X, \rational_l)$ has integer coefficients for each $j$. In particular, if for some positive integer $m$ a primitive $m$-th root of unity appears with multiplicity $r$ as an eigenvalue of $g^*|H^j_{\mathrm{et}}(X, \rational_l)$, then so does each of its conjugates.
        \item The characteristic polynomial of $g^*$ does not depend on the choice of cohomology, $l$-adic or crystalline.
    \end{enumerate}
\end{proposition}

In \cite{keumK3order2016}, Keum classifies the automorphisms $g$ of $K3$ surfaces of order $5$ by their fixed locus and calculates the eigenvalues of the action on the second \'etale cohomology. Matsumoto shows the fixed point set consists of two points if the quotient surface $X/\langle g\rangle$ is a $K3$ surface (with rational double points).

\begin{proposition}[\cite{keumK3order2016} Proposition 9.1,\cite{matsumotoINSEPARABLE2023} Theorem 6.11]\label{prop:keum5}
    Let $g$ be an automorphism of order $5$ of a $K3$ surface $X$ over an algebraically closed
field of characteristic $p=5$. Then one of the following occurs:
\begin{enumerate}
\item the fixed locus $X^g$ contains a curve of arithmetic genus $2$ and $X/\langle g\rangle$ is rational;
\item $X^g$ is the support of a fibre $F_0$ of a fibration $\psi: X\to \projsp^1$ of curves of arithmetic genus $1$, with or without a section, $F_0$ is of type $IV$ or $III^*$, $g$ acts on $\projsp^1$ nontrivially, $X/\langle g\rangle$ is rational and $g^*|H^2_{\mathrm{et}}(X,\rational_l)$, $l\neq 5$, has eigenvalues
\[ 
    [g^*]=[1,\, 1.5,\, (\zeta_5:4).4]\,\,\text{ or }\,\, [1,\, 1.9,\,(\zeta_5:4).3],
\]
respectively if $F_0$ is of type $IV$ or $III^*$;

\item  $X^g$ consists of a point, $X/\langle g\rangle$ is a rational surface, $X$ admits an $g$-invariant genus-1 fibration with a fibre $F_0$ of type $IV$ whose singular point is $X^g$, and $g^*|H^2_{\mathrm{et}}(X,\rational_l)$ has eigenvalues
\[
    [g^*]=[1,\, 1.5,\, (\zeta_5:4).4];
\]

\item  $X^g$ consists of two points, $X/\langle g\rangle$ is a $K3$ surface with two rational double points of type $E_8$, and $g^*|H^2_{\rm et}(X,\rational_l)$ has eigenvalues
\[
    [g^*]=[1,\, 1.5,\, (\zeta_5:4).4].
\]
In this case $X$ has height $1$.
\end{enumerate}
      where the first eigenvalue corresponds to an $g$-invariant ample divisor.
\end{proposition}

\begin{proposition}[\cite{keumK3order2016} Lemma 9.6.]\label{prop:order25}
    There is no automorphism of order $25$ on a $K3$ surface in characteristic $5$.
\end{proposition}

\subsection{Wild automorphisms with finite fixed locus}

We now examine the case where a symplectic automorphism $g$ of order $p$ has finitely many, and at least one, fixed points. Let $X$ be a $K3$ surface over an algebraically closed field $k$ of characteristic $p$ and $g$ be a symplectic automorphism order $p$ of $X$ with finite fixed points. 

Let $G = \langle g \rangle$, and $\pi \colon X \to Y = X/G$ the quotient morphism. By \cite[Lemma~2.1 and Theorem~2.4]{dolgachevkeumwildpcyclick32001}, $Y$ has trivial dualizing sheaf $\omega_Y \cong \mathcal{O}_Y$ and $H^1(Y,\mathcal{O}_Y) = 0$. In particular, $H^2(Y,\mathcal{O}_Y) \cong k$ by Serre duality.

For a $G$-sheaf of abelian groups $\mathcal{F}$ on $X$, let $\pi_*^G\mathcal{F}$ be the sheaf on $Y$ given by $U \mapsto \Gamma(\pi^{-1}(U), \mathcal{F})^G$, and let $\mathcal{H}^j(G, \mathcal{F}) \defeq R^j\pi_*^G\mathcal{F}$. Let $H^n(X; G, \mathcal{F}) \defeq R^n\Gamma^G(X, \mathcal{F})$. The two factorizations
\[
    \Gamma^G(X,\text{\textendash}) = \Gamma(Y, \text{\textendash}) \circ \pi_*^G = (\text{\textendash})^G \circ \Gamma(X, \text{\textendash})
\]
yield two Grothendieck spectral sequences:
\begin{gather*}
    'E_2^{i,j} = H^i(Y, \mathcal{H}^j(G,\mathcal{F})) \Longrightarrow H^{i+j}(X; G, \mathcal{F}), \\
    ''E_2^{i,j} = H^i(G, H^j(X,\mathcal{F})) \Longrightarrow H^{i+j}(X; G, \mathcal{F}).
\end{gather*}
We apply these spectral sequences to $\mathcal{F} = W_r\mathcal{O}_X$ and abbreviate $H^n(X; G, W_r\mathcal{O}_X)$ to $H^n$, or to $H^n_r$ when we need to specify $r$.

Since $G = \langle g \rangle$ is cyclic of order $p$, the trivial $G$-module $\integers$ admits the standard periodic free $\integers[G]$-resolution $P_\bullet \to \integers$ given by
\begin{equation}\label{eq:freeresolution}
    \cdots \xrightarrow{T} \integers[G] \xrightarrow{g-1} \integers[G] \xrightarrow{T} \integers[G] \xrightarrow{g-1} \integers[G] \xrightarrow{\varepsilon} \integers \to 0,
\end{equation}
where $T = 1 + g + \cdots + g^{p-1}$ and $\varepsilon$ is the augmentation map. For any $G$-module $M$, it follows from \eqref{eq:freeresolution} that
\begin{equation}\label{eq:groupcohomologies}
    H^i(G, M) \cong
    \begin{cases}
        \Ker(g-1) & \text{for } i = 0, \\
        \Ker(T) / \Imag(g-1) & \text{for } i > 0 \text{ odd}, \\
        \Ker(g-1) / \Imag(T) & \text{for } i > 0 \text{ even},
    \end{cases}
\end{equation}
where $g-1$ and $T$ are regarded as endomorphisms of $M$.

\begin{lemma}\label{lem:crystalline}
    For every integer $r \ge 1$, we have
    \begin{gather*}
        H^j(X, W_r\mathcal{O}_X) = H^j(Y, W_r\mathcal{O}_Y) = 0 \quad \text{for } j = 1 \text{ and } j > 2, \\
        \length_{W} H^2(X, W_r\mathcal{O}_X) = \length_{W} H^2(Y, W_r\mathcal{O}_Y) = r.
    \end{gather*}
\end{lemma}
\begin{proof}
    For $r \geq 1$, consider the short exact sequence of sheaves
    \[
        0 \to W_r\mathcal{O}_X \xrightarrow{V} W_{r+1}\mathcal{O}_X \xrightarrow{R^r} \mathcal{O}_X \to 0.
    \]
    Since $H^j(X, \mathcal{O}_X) = 0$ for $j = 1$ and $j > 2$, induction on $r$ yields $H^j(X, W_r\mathcal{O}_X) = 0$ for all $r \geq 1$ whenever $j = 1$ or $j > 2$.

    From the associated long exact sequence in cohomology, we obtain a short exact sequence of abelian groups
    \[
        0 \to H^2(X, W_r\mathcal{O}_X) \xrightarrow{V} H^2(X, W_{r+1}\mathcal{O}_X) \xrightarrow{R^r} H^2(X, \mathcal{O}_X) \to 0,
    \]
    where $R^r$ is $W$-linear and $V$ is $\sigma^{-1}$-semilinear. Since $k$ is perfect, $\sigma$ is an automorphism of $W$, so the $\sigma^{-1}$-semilinear isomorphism $V \colon H^2(X, \mathcal{O}_X) \xrightarrow{\sim} \Ker(R^r)$ preserves $W$-length. Thus, together with $H^2(X, \mathcal{O}_X) \cong k$, this gives 
    \[
        \length_{W} H^2(X, W_{r+1}\mathcal{O}_X) = \length_{W} H^2(X, W_r\mathcal{O}_X) + 1,
    \]
    and by induction on $r$ we have $\length_{W} H^2(X, W_r\mathcal{O}_X) = r$. The same argument applies to $Y$.
\end{proof}

\begin{proposition}\label{prop:length'E}
    Let $r$ be a positive integer. Then
    \[
        r=\length_{W} H_r^3+\length_{W} H_r^2-\length_{W} H_r^1-\length_{W} H_r^4.
    \]
\end{proposition}

\begin{proof}
    Let $X^G$ be the fixed point set of $G$. We have $\mathcal{H}^0(G, W_r\mathcal{O}_X)=W_r\mathcal{O}_Y$. For $j > 0$, the sheaf $\mathcal{H}^j(G, W_r\mathcal{O}_X)$ vanishes on $Y \setminus \pi(X^G)$: for $r = 1$ this follows from \cite[Corollary~1.2]{dolgachevkeumwildpcyclick32001}, and the general case is obtained by induction on $r$, using the long exact sequence associated with the short exact sequence of $G$-sheaves
    \[
        0 \to W_{r-1}\mathcal{O}_X \xrightarrow{V} W_r\mathcal{O}_X \xrightarrow{R^{r-1}} \mathcal{O}_X \to 0.
    \]
    Thus $\mathcal{H}^j(G, W_r\mathcal{O}_X)$ is a skyscraper sheaf supported on $\pi(X^G)$ for every $j > 0$.

    Moreover, these sheaves are coherent $W_r\mathcal{O}_Y$-modules since $\pi$ is finite and $k$ is perfect, so their global sections have finite $W$-length.

    Consequently, ${'E_2^{i,j}} = 0$ for $i,j>0$, while ${'E_2^{i,0}} = 0$ for $i \neq 0,2$ by Lemma~\ref{lem:crystalline}. Therefore the spectral sequence ${'E_2^{i,j}}\Rightarrow H^{i+j}_r$ yields an exact sequence
    \[
        0 \to H^1_r \to {'E_2^{0,1}} \xrightarrow{d_2^{0,1}} {'E_2^{2,0}}
        \to H^2_r \to {'E_2^{0,2}} \to 0
    \]
    and isomorphisms $H^n_r \cong {'E_2^{0,n}}$ for $n \geq 3$. By these isomorphisms and the periodicity in \eqref{eq:groupcohomologies}, we have ${'E_2^{0,1}} \cong {'E_2^{0,3}} \cong H^3_r$ and
    ${'E_2^{0,2}} \cong {'E_2^{0,4}} \cong H^4_r$. Substituting these and ${'E_2^{2,0}} = H^2(Y, W_r\mathcal{O}_Y)$ into the exact sequence above, we obtain an exact sequence of $W$-modules
    \[
        0 \to H^1_r \to H^3_r \to H^2(Y, W_r\mathcal{O}_Y)
        \to H^2_r \to H^4_r \to 0.
    \]
    The assertion now follows by taking the alternating sum of lengths and using the equality $\length_W H^2(Y, W_r\mathcal{O}_Y) = r$ from Lemma~\ref{lem:crystalline}.
\end{proof}

\begin{lemma}\label{lem:lengthati0}
    For all positive integers $r$ and $i$, we have $H^i(G, H^0(X, W_r\mathcal{O}_X)) \cong k$ as $W$-modules. In particular, $\length_{W} H^i(G, H^0(X, W_r\mathcal{O}_X)) = 1$.
\end{lemma}
\begin{proof}
    Since $G$ acts trivially on $H^0(X, W_r\mathcal{O}_X)=W_r(k)$, the operators $g-1$ and $T$ act on $W_r(k)$ as zero and as multiplication by $p$, respectively. By \eqref{eq:groupcohomologies}, we obtain
    \[
        H^i(G, W_r(k)) \cong
        \begin{cases}
            W_r(k)[p] & \text{if } i \text{ is odd}, \\
            W_r(k)/pW_r(k) & \text{if } i \text{ is even}.
        \end{cases}
    \]
    Since $k$ is perfect, we have $W_r(k) \cong W/p^r W$. Hence $W_r(k)[p] \cong p^{r-1}W/p^r W$ and $W_r(k)/pW_r(k) \cong W/pW$. Both are isomorphic to $k$ as $W$-modules.
\end{proof}

\begin{lemma}\label{lem:Herbrand}
    For every integer $r \geq 1$, we have
    \[
        \length_{W} H^1(G, H^2(X, W_r\mathcal{O}_X)) = \length_{W} H^2(G, H^2(X, W_r\mathcal{O}_X)).
    \]
\end{lemma}
\begin{proof}
    Let $M= H^2(X, W_r\mathcal{O}_X)$. By Lemma~\ref{lem:crystalline}, $M$ has finite $W$-length. Since $T$ and $g-1$ act $W$-linearly on $M$, additivity of $W$-length gives
    \begin{align*}
        \length_{W} M
        &= \length_{W}(\Ker T) + \length_{W}(\Imag T) \\
        &= \length_{W}(\Ker(g-1)) + \length_{W}(\Imag(g-1)).
    \end{align*}
    Rearranging the terms, we obtain
    \[
        \length_{W}(\Ker T) - \length_{W}(\Imag(g-1))= \length_{W}(\Ker(g-1)) - \length_{W}(\Imag T).
    \]
    By \eqref{eq:groupcohomologies}, this is precisely $\length_{W} H^1(G, M) = \length_{W} H^2(G, M)$.
\end{proof}

By Lemma~\ref{lem:crystalline}, we have ${''E_2^{i,j}} = 0$ for $j \neq 0, 2$. Hence $d_2 = 0$ and ${''E_3^{i,j}} = {''E_2^{i,j}}$. The only possibly nonzero differentials in this spectral sequence are $d_3^{i,2} \colon {''E_3^{i,2}} \to {''E_3^{i+3,0}}$ for $i \geq 0$.

Using the identifications in \eqref{eq:groupcohomologies}, we define $t \colon {''E_2^{0,2}} \to {''E_2^{2,2}}$ to be the natural surjection
\begin{align*}
    {''E_2^{0,2}} &= H^0(G, H^2(X, W_r\mathcal{O}_X)) \cong \Ker(g-1) \\
    &\longrightarrow \Ker(g-1)/\Imag(T) \cong H^2(G, H^2(X, W_r\mathcal{O}_X)) = {''E_2^{2,2}}.
\end{align*}
By \eqref{eq:groupcohomologies}, we also have a canonical isomorphism $u:{''E_2^{3,0}} \xrightarrow{\sim} {''E_2^{5,0}}$.

\begin{lemma}\label{lem:commutative}
    The diagram
    \[
        \begin{tikzcd}
            {''E_2^{0,2}} \ar[r, "t"] \ar[d, "d_3^{0,2}"'] & {''E_2^{2,2}} \ar[d, "d_3^{2,2}"] \\
            {''E_2^{3,0}} \ar[r, "u"] & {''E_2^{5,0}}
        \end{tikzcd}
    \]
    commutes. In particular, $d_3^{0,2}$ is surjective if and only if $d_3^{2,2}$ is.
\end{lemma}
\begin{proof}
    Let $\mathcal{I}^\bullet$ be a resolution of $\mathcal{F}$ by injective $G$-sheaves. From the $E_2$-page onward, the spectral sequence $''E$ can be computed by the double complex
    \[
        D^{i,j} = \operatorname{Hom}_{\integers[G]}(P_i, \Gamma(X, \mathcal{I}^j)),
    \]
    where $P_\bullet$ is the periodic free resolution in \eqref{eq:freeresolution}. Since $P_{i+2} = P_i$ with the same differentials, the identity maps $D^{i,j} \to D^{i+2,j}$ form a morphism of double complexes shifting the first index by $2$. No sign appears since the shift is even. This morphism induces maps
    \[
        s_r \colon {''E_r^{i,j}} \to {''E_r^{i+2,j}}
    \]
    commuting with the differentials $d_r$. Since $s_1$ is the identity map of $H^j(X, W_r\mathcal{O}_X)$, the map $s_3 \colon {''E_3^{0,2}} \to {''E_3^{2,2}}$ is $t$, and $s_3 \colon {''E_3^{3,0}} \to {''E_3^{5,0}}$ is $u$. Hence $d_3^{2,2} \circ t = u \circ d_3^{0,2}$, that is, the diagram commutes. The last assertion follows since $t$ is surjective and $u$ is an isomorphism.
\end{proof}

\begin{proposition}\label{prop:GtrivonWr}
    For every integer $r \ge 1$, the group $G$ acts trivially on $H^2(X, W_r\mathcal{O}_X)$.
\end{proposition}
\begin{proof}
    Fix an integer $r \ge 1$. For $n \ge 0$, set $\varepsilon_n \defeq \length_W \Coker(d_3^{n,2})$. Since $\length_W {''E_2^{i,0}} = 1$ for all $i \ge 1$ by Lemma~\ref{lem:lengthati0}, we have $\varepsilon_n \in \{0, 1\}$. Moreover, $\varepsilon_n = 0$ if and only if $d_3^{n,2}$ is surjective.

    Since the only possibly nonzero differentials in ${''E}$ are $d_3^{i,2}$, the spectral sequence degenerates at the $E_4$-page. The abutment filtration on $H^n$ therefore yields an isomorphism $H^1 \cong {''E_2^{1,0}}$ and short exact sequences of $W$-modules
    \begin{gather*}
        0 \to {''E_2^{2,0}} \to H^2 \to \Ker(d_3^{0,2}) \to 0, \\
        0 \to \Coker(d_3^{n,2}) \to H^{n+3} \to \Ker(d_3^{n+1,2}) \to 0 \quad (n \ge 0).
    \end{gather*}
    Taking $W$-lengths and applying Lemma~\ref{lem:lengthati0}, we obtain
    \begin{align*}
        &\length_W H^1 = 1, \\
        &\length_W H^2 = \length_W \Ker(d_3^{0,2}) + 1, \\
        &\length_W H^{n+3} = \length_W \Ker(d_3^{n+1,2}) + \varepsilon_n \quad (n \ge 0).
    \end{align*}
    Similarly, the exact sequences of $W$-modules
    \[
        0 \to \Ker(d_3^{n,2}) \to {''E_2^{n,2}} \xrightarrow{d_3^{n,2}} {''E_2^{n+3,0}} \to \Coker(d_3^{n,2}) \to 0
    \]
    together with Lemma~\ref{lem:lengthati0} give
    \[
        \length_W \Ker(d_3^{n,2}) = \length_W {''E_2^{n,2}} - 1 + \varepsilon_n \quad (n \ge 0).
    \]
    Substituting these expressions into the formula in Proposition~\ref{prop:length'E} and applying Lemma~\ref{lem:Herbrand}, we obtain
    \begin{align*}
        r
        &= \length_W H^3+ \length_W H^2  - \length_W H^1 - \length_W H^4 \\
        &= (\length_W {''E_2^{1,2}} - 1 + \varepsilon_1 + \varepsilon_0) + (\length_W {''E_2^{0,2}} + \varepsilon_0) \\
        &\qquad\quad{} -1     - (\length_W {''E_2^{2,2}} - 1 + \varepsilon_2 + \varepsilon_1) \\
        &= \length_W {''E_2^{0,2}} + 2\varepsilon_0 - \varepsilon_2 - 1.
    \end{align*}
    Now ${''E_2^{0,2}} = H^0(G, H^2(X, W_r\mathcal{O}_X)) = H^2(X, W_r\mathcal{O}_X)^G$ is a $W$-submodule of $H^2(X, W_r\mathcal{O}_X)$, which has $W$-length $r$ by Lemma~\ref{lem:crystalline}. Hence $\length_W {''E_2^{0,2}} \leq r$, and so $2\varepsilon_0 - \varepsilon_2 - 1 \ge 0$. As $\varepsilon_0, \varepsilon_2 \in \{0, 1\}$, this forces $\varepsilon_0 = 1$, that is, $d_3^{0,2}$ is not surjective. By Lemma~\ref{lem:commutative}, $d_3^{2,2}$ is not surjective either, whence $\varepsilon_2 = 1$. Therefore $\length_W {''E_2^{0,2}} = r = \length_W H^2(X, W_r\mathcal{O}_X)$, which implies $H^2(X, W_r\mathcal{O}_X)^G = H^2(X, W_r\mathcal{O}_X)$. Thus $G$ acts trivially on $H^2(X, W_r\mathcal{O}_X)$.
\end{proof}

\begin{corollary}\label{cor:GtrivonW}
    The group $G$ acts trivially on $H^2(X, W\mathcal{O}_X)$.
\end{corollary}
\begin{proof}
    Since $H^1(X, W_r\mathcal{O}_X) = 0$ for all $r \geq 1$ by Lemma~\ref{lem:crystalline}, we have a $G$-equivariant isomorphism $H^2(X, W\mathcal{O}_X) \cong \varprojlim_r H^2(X, W_r\mathcal{O}_X)$. The claim therefore follows from Proposition~\ref{prop:GtrivonWr}.
\end{proof}

\section{Supersingular case}\label{sec:supersingular}

\begin{theorem}\label{thm:ssgeneral}
    Let $X$ be a supersingular $K3$ surface in characteristic $5$ with Artin invariant $\sigma$, and let $g\in\Aut(X)$ be an automorphism of order $5$.
\begin{enumerate}
    \item The characteristic polynomial of $g^*$ on $\NS(X)\otimes\rational$ is either $(T-1)^6\Phi_5(T)^4$ or $(T-1)^2\Phi_5(T)^5$.
    \item The saturation of $\langle g\rangle$ and the coinvariant lattice $\NS(X)_{\langle g\rangle}$ fall into one of the following three cases (with lattices in H\"ohn--Mason \cite[Table~1]{hoehnmason2902016} taken up to sign):
    \begin{enumerate}
        \item if the characteristic polynomial is $(T-1)^6\Phi_5(T)^4$, then the saturation is $D_{10}$ and $\NS(X)_{\langle g\rangle}$ is No.~20 in \cite[Table~1]{hoehnmason2902016};
        \item if the characteristic polynomial is $(T-1)^2\Phi_5(T)^5$ and $\ell_5(S_{\langle g\rangle}(X))=3$, then the saturation is $5^{1+2}_+:4$ and $\NS(X)_{\langle g\rangle})$ is No.~122 in \cite[Table~1]{hoehnmason2902016};
        \item if the characteristic polynomial is $(T-1)^2\Phi_5(T)^5$ and $\ell_5(S_{\langle g\rangle}(X))=5$, then the saturation is $C_5$ and $\NS(X)_{\langle g\rangle}$ is isometric to the lattice $N$ defined in \ref{subsec:Ndefinition}.
    \end{enumerate}
    \item If $G$ is a finite group of symplectic automorphisms of $X$, then $5^4\nmid |G|$.
    \item We have $\sigma\leq 5$, $\sigma\leq 2$, or $\sigma\in\{2,3\}$ in cases~(a), (b), and~(c) of~(2), respectively.
\end{enumerate}
\end{theorem}
\begin{proof}
    Let $L = \NS(X)$. By the faithfulness of $\Aut_s(X)\to O(L)$ \cite{keumK3order2016}, $g^*$ acts nontrivially on $L$, so the characteristic polynomial of $g^*|_{L\otimes\rational}$ has the form
\[
    (T-1)^{22-4m}\Phi_5(T)^m, \qquad 1\leq m\leq 5.
\]
By Lemma~\ref{lem:wangzheng}~(1), we have
\[
    \ell(L_{\langle g\rangle}) \leq \frac{\rank L_{\langle g\rangle}}{4} = m \leq 5.
\]

We first consider the case $\ell(L_{\langle g\rangle})=5$. Then $m=5$, $\rank L_{\langle g\rangle}=20$, and $\rank L^{\langle g\rangle}=2$. By Theorem~\ref{thm:unique20}, the lattice $L_{\langle g\rangle}$ is isometric to the lattice $N$ defined in \ref{subsec:Ndefinition}, and by Theorem~\ref{thm:Oplus}, the saturation of $\langle g\rangle$ is $\langle g\rangle\cong C_5$ itself. We obtain
\begin{gather*}
    2\sigma = \ell(L) \leq \ell(L_{\langle g\rangle})+\ell(L^{\langle g\rangle}) \leq 5+2, \\
    5 = \ell(L_{\langle g\rangle}) \leq \ell(L)+\ell(L^{\langle g\rangle}) \leq 2\sigma+2,
\end{gather*}
which yields $\sigma\in\{2,3\}$.

Now assume that $\ell(L_{\langle g\rangle})\leq 4$. Recall that $(\langle g\rangle, L_{\langle g\rangle})$ is a Leech pair, and satisfies
\[
    \rank L_{\langle g\rangle}+\ell(L_{\langle g\rangle})\leq 4m+4\leq 24.
\]
Therefore, $L_{\langle g\rangle}$ embeds primitively into the Leech lattice $\leech$, and the action of $\langle g\rangle$ extends to an action on $\leech$ with coinvariant lattice $L_{\langle g\rangle}$. Since every element of order $5$ in $\mathrm{Co}_0$ has coinvariant rank at least $16$, we must have $m=4$ or $m=5$. From the classification in \cite[Table~1]{hoehnmason2902016}, there are only two possibilities:
\begin{itemize}
    \item if $m=4$, then $L_{\langle g\rangle}$ is No.~20 in \cite[Table~1]{hoehnmason2902016} with $\ell(L_{\langle g\rangle})=4$, and the saturation of $\langle g\rangle$ is the dihedral group $D_{10}$ of order $10$;
    \item if $m=5$, then $L_{\langle g\rangle}$ is No.~122 in \cite[Table~1]{hoehnmason2902016} with $\ell(L_{\langle g\rangle})=3$, and the saturation of $\langle g\rangle$ is the semidirect product $5^{1+2}_+{:}4$ of the extraspecial $5$-group $5^{1+2}_+$ of plus type and the cyclic group of order $4$.
\end{itemize}
In the case $m=4$, the inequality
\[
    2\sigma = \ell(L) \leq \ell(L^{\langle g\rangle})+\ell(L_{\langle g\rangle}) \leq 6+4 = 10
\]
gives $\sigma\leq 5$. In the case $m=5$, we similarly have
\[
    2\sigma = \ell(L) \leq \ell(L^{\langle g\rangle})+\ell(L_{\langle g\rangle}) \leq 2+3 = 5,
\]
and hence $\sigma\leq 2$. This proves (1), (2), and (4).

Finally, to prove (3), let $G$ be a finite group of symplectic automorphisms of $X$, and let $P$ be a Sylow $5$-subgroup of $G$. If $|P|\leq 5$, there is nothing to show, so assume that $|P|\geq 25$. By (1), each nontrivial element of $P$ has trace $2$ or $-3$ on $L\otimes\rational$. 

Let $s$ denote the number of subgroups of order $5$ with coinvariant lattice of rank $20$. Character averaging yields
\begin{equation}\label{eq:LP}
    |P|(\rank L^P-2)=20(1-s).
\end{equation}
Since $L^P$ contains a $P$-invariant ample divisor class, we have $\rank L^P\geq 1$. By $|P|\geq 25$, the rank of $L^P$ is at most $2$. If $\rank L^P=1$, \eqref{eq:LP} shows $4\mid |P|$. Hence $\rank L^P=2$ and $s=1$. Thus $P$ contains exactly one subgroup $H\subset P$ consisting of elements of trace $-3$.
We have $\rank L^P=\rank L^H=2$, thus $P$ is contained in the saturation of $H$, which yields $P\subseteq 5^{1+2}_+$.
\end{proof}

\begin{corollary}\label{cor:noIIIstar}
    There is no wild automorphism of order $5$ on a supersingular $K3$ surface whose fixed point set is the support of a singular fiber of a genus-1 fiber of type $\mathrm{III}^*$.
\end{corollary}

\subsection{Conway type}

We consider the case where $P$ consists of elements $g$ with $\ell_5(L_{\langle g\rangle})\leq 4$ where $L=\NS(X)$.

\begin{proposition}\label{prop:conwaytype}
    Assume that $\sigma\geq 2$. Let $G$ be a finite wild symplectic automorphism group of $X$, let $\tilde{G}$ be the saturation of $G$, let $P$ be a Sylow $5$-subgroup of $\tilde{G}$, and $r=\rank L^G$. If $\ell_5(L_{\langle g\rangle})\leq 4$ for every element $g\in P$ of order $5$, then $(G,L_G)$ is a Leech pair that embeds into $(\mathrm{Co}_0,\leech)$. Moreover, the possible values of $\sigma$, $r$, $L_G$ (indexed by \cite[Table~1]{hoehnmason2902016}), and $\tilde{G}$ are given by the following table:
\begin{center}
\begin{tabular}{c|c|c|c}
$\sigma$ & $r$ & H\"ohn--Mason No. & $\tilde{G}$ \\
\hline
$2,\dots,4$ & $6$ & $20$ & $D_{10}$ \\
$2$ & $4$ & $44$ & $\Alt_5$ \\
$2,3$ & $4$ & $53$ & $\operatorname{Hol}(5)$ \\
$2$ & $3$ & $82$ & $\Sym_5$ \\
$2$ & $2$ & $122$ & $5^{1+2}_+{:}4$ \\
$2$ & $2$ & $128$ & $\Alt_{3,5}$
\end{tabular}
\end{center}
\end{proposition}
\begin{proof}
    We may assume that $G$ is saturated. Let $P$ be a Sylow $5$-subgroup of $G$. By Theorem~\ref{thm:ssgeneral}, the assumption $\ell_5(L_{\langle g\rangle})\leq 4$ imply that $P\cong C_5$ with $L_P$ No.~20 in \cite[Table~1]{hoehnmason2902016}, $\rank L^P=6$ and $2\leq\sigma\leq 5$, or $P\cong 5^{1+2}_+$ with $L_P$ No.~122, $\rank L^P=2$ and $\sigma=2$.

For every prime $l\neq 5$, the lattice $L$ is $l$-unimodular, hence $\ell_l(L_G)=\ell_l(L^G)\leq \rank L^G=r$. The inclusion $L^G\subseteq L^P$ and a $G$-invariant ample class give $1\leq r\leq 6$ if $P\cong C_5$, and $1\leq r\leq 2$ if $P\cong 5^{1+2}_+$. The rank of $(L_G)^P=L_G\cap L^P$ is
\[
    \rank (L_G)^P = \rank L^P - \rank L^G =
    \begin{cases}
        6-r & \text{if } P\cong C_5, \\
        2-r & \text{if } P\cong 5^{1+2}_+.
    \end{cases}
\]

First suppose that $P\cong C_5$. By Lemma~\ref{lem:wangzheng}, we have
\[
    \ell_5(L_G)\leq \frac{\rank L_G - \rank (L_G)^P}{4} = \frac{(22-r)-(6-r)}{4} = 4.
\]
By Corollary~\ref{cor:elleq}, equality $\ell_5(L_G)=4$ holds only if $L_G = L_P\oplus (L_G)^P$. In that case,
\[
    4 = \ell_5(L_G) = \ell_5(L_P) + \ell_5((L_G)^P) = 4 + \ell_5((L_G)^P),
\]
so $(L_G)^P$ is $5$-unimodular and the $5$-part of $A_{L_G}$ is isometric to $A_{L_P}$, which has genus $5^{+4}$. 

If moreover $r=1$, then $\ell_5(L^G)\leq 1$, and Lemma~\ref{lem:pelem} gives 
\[
    2\sigma=4+\ell_5(L^G)-2\ell_5(L/(L^G\oplus L_G)).
\]
Parity forces $\ell_5(L^G)=0$, whence $A_L\cong A_{L_P}$, contradicting that the $5$-part of the genus of $L$ has sign $-1$ while $A_{L_P}$ has genus $5^{+4}$.

Hence $r\geq 2$ whenever $\ell_5(L_G)=4$, and in all cases
\[
    \rank L_G + \ell(L_G) \leq 22 - r + \max\{\ell_5(L_G), r\} \leq 24.
\]

    Now suppose that $P\cong 5^{1+2}_+$. Then
\[
    \ell_5(L_G) \leq \ell_5(L_P) + \ell_5((L_G)^P) \leq 3 + (2-r) = 5-r.
\]

Suppose that $\ell_5(L_G)=4$. Then $r=1$ and $\ell_5((L_G)^P)=1$. By Lemma~\ref{lem:pelem} we have $\ell_5(L_G/(L_P\oplus (L_G)^P))=0$. Since $A_{L_P}$ is a $5$-group, this yields the orthogonal decomposition $L_G = L_P \oplus (L_G)^P$.
    
    Let $v\in (L_G)^P$ be a generator, $2d=v^2$ be its norm and $p_1$ and $p_2$ be the projections to $L_P$ and $(L_G)^P$. Note that $5\mid d$ and that the class of $(1/2d)v$ generates $A_{(L_G)^P}$. 
    
    Take an element $h\in G$. As $h$ acts on the discriminant group $A_{L_G}$ trivially, one has
    \[
        \left[\frac{v}{2d}\right]=\left[h\left(\frac{v}{2d}\right)\right]=\left[\frac{1}{2d}p_1(h(v))\right]+\left[\frac{1}{2d}p_2(h(v))\right].
    \]
    Therefore
    \[
        \left[\frac{1}{2d}p_2(h(v))\right]=\left[\frac{v}{2d}\right]
    \]
    in $A_{(L_G)^P}$. This shows
    \[
        h\left(\frac{v}{2d}\right)^2\leq  p_2h\left(\frac{v}{2d}\right)^2\leq \left(\frac{v}{2d}\right)^2
    \]
    and, since $h$ is an isometry, equality holds throughout. Thus $h(v/2d)=v/2d$ by $d\neq 1$. This contradicts $v\in L_G$.

    Therefore $\ell_5(L_G)\leq 3$, whence
\[
    \rank L_G + \ell(L_G) \leq 22 - r + \max\{\ell_5(L_G), r\} \leq 24.
\]

    In either case, $(G, L_G)$ embeds into $(\mathrm{Co}_0, \leech)$, and we have
\begin{equation}\label{eq:ineqsigmar}
    2\sigma = \ell_5(L) \leq \ell_5(L_G) + \ell_5(L^G) \leq \ell_5(L_G) + r.
\end{equation}
The invariant lattice of the saturation $\tilde{G}$ in $\leech$ has rank $24-\rank L_G = r+2$, and $\ell_l(L_G)\leq r$ for all $l\neq 5$. Among the groups in \cite[Table~1]{hoehnmason2902016}, the candidates satisfying these conditions are listed below:
\begin{center}
\begin{tabular}{c|c|c|c|c}
$\sigma$ & $r$ & H\"ohn--Mason No. & $\tilde{G}$ & genus of $\leech_{\tilde{G}}$ \\
\hline
$2,\dots,5$ & $6$ & $20$ & $D_{10}$               & $5^{+4}$ \\
$2,3$       & $4$ & $44$ & $\Alt_5$               & $2^{-2}_{\mathrm{II}}3^{+1}5^{-2}$ \\
$2,3$       & $4$ & $53$ & $\operatorname{Hol}(5)$& $2^{+2}_25^{+3}$ \\
$2$         & $3$ & $69$ & $M_{20}$               & $2^{-2}_{\mathrm{II}} 8^{+1}_1 5^{-1}$ \\
$2$         & $3$ & $72$ & $\Alt_6$               & $4^{-1}_5 3^{+2} 5^{+1}$ \\
$2$         & $3$ & $82$ & $\Sym_5$               & $4^{-1}_3 3^{+1} 5^{-2}$ \\
$2$         & $2$ & $122$& $5^{1+2}_+{:}4$        & $5^{+3}$ \\
$2$         & $2$ & $128$& $\Alt_{3,5}$           & $3^{-2}5^{-2}$
\end{tabular}
\end{center}

It remains to narrow down these candidates. Let $\varepsilon$ be the sign of the $5$-part of the genus of $L_G$ and let $n$ be the order of the prime-to-$5$ part of $A_{L_G}$. Since $L$ is $l$-unimodular for $l\neq 5$, $n$ equals that of $A_{L^G}$ and therefore the determinant of $L^G$ is equal to $\pm n$ times a power of $5$.

Suppose that $r+\ell_5(L_G)=2\sigma$. Then \eqref{eq:ineqsigmar} shows that $\ell_5(L^G)=r$. Since the Sylow $5$-subgroup of $A_{L_G}$ is $5$-elementary, we have $\ell_5(L/L^G\oplus L_G)=0$ and $5A_{L^G}^{(5)}\cong 5A_L^{(5)}=0$ by Lemma~\ref{lem:pelem}. Thus $A_L = A_{L_G}^{(5)}\oplus A_{L^G}^{(5)}$. In particular, $A_{L^G}^{(5)}$ is $5$-elementary. 
Since $\left(\frac{-1}{5}\right)=1$, the sign of the $5$-part of the genus of $L^G$ is $\left(\frac{n}{5}\right)$. On the other hand, the $5$-part of the genus of $L$ has sign $-1$, so we have
\[
    \varepsilon\left(\frac{n}{5}\right) = -1.
\]
This excludes Nos.~69 and~72 at $\sigma=2$, No.~44 at $\sigma=3$, and No.~20 at $\sigma=5$.
\end{proof}

Denote by $S_i$ the negative-definite coinvariant lattice corresponding to the group $G$ of No.~$i$ in \cite[Table~1]{hoehnmason2902016}. We next prove that the coinvariant lattices of the saturated pairs embed primitively into $N_{5,\sigma}$. By the crystalline Torelli theorem, such a primitive embedding shows that $G$ indeed acts symplectically on every supersingular $K3$ surface with Artin invariant $\sigma$. Since $D_{10}\subset\operatorname{Hol}(5)\subset\Sym_5\subset\Alt_{3,5}$ and $\Alt_5\subset\Sym_5$, it suffices to prove the following.
\begin{proposition}\label{prop:existenceconway}
    There exist primitive embeddings
    \[
        S_{20}\hookrightarrow N_{5,4}, \qquad
        S_{53}\hookrightarrow N_{5,3}, \qquad
        S_{i}\hookrightarrow N_{5,2}\quad (i=122,128).
    \]
\end{proposition}
\begin{proof}
    Let $U$ be the even unimodular hyperbolic lattice of rank $2$ and $B_5$ be the even lattice of signature $(1,1)$ with Gram matrix $\begin{pmatrix} 2 & 1 \\ 1 & -2 \end{pmatrix}$, whose genus is $5^{-1}$.
    \begin{itemize}
        \item Both $S_{128}$ (genus $3^{-2}5^{-2}$) and $U(15)$ (genus $3^{-2}5^{+2}$) have $3$-elementary discriminant form of type $3^{-2}$, which is anti-isometric to itself. Gluing $S_{128}$ and $U(15)$ along the $3$-part yields $N_{5,2}$ (cf.\ \cite[Remark~9.2]{ohashischuettFiniteSymplecticAutomorphism2026}).
        \item Since $S_{122}$ has genus $5^{+3}$, the direct sum $S_{122}\oplus B_5$ has genus $5^{-4}$, hence $S_{122}\oplus B_5\cong N_{5,2}$.
        \item The lattice $U(5)\oplus\langle -2\rangle\oplus\langle -10\rangle$ has signature $(1,3)$ and genus $2^{-2}_6 5^{-3}$. Its $2$-adic discriminant quadratic form $\langle -1/2, -5/2\rangle = \langle -1/2, -1/2\rangle \pmod{2\integers}$ is anti-isometric to the $2$-part $2^{+2}_2$ of $A_{S_{53}}$. Gluing $S_{53}$ (genus $2^{+2}_2 5^{+3}$) and $U(5)\oplus\langle -2\rangle\oplus\langle -10\rangle$ along the $2$-part yields a lattice of genus $5^{-6}$, hence $N_{5,3}$.
        \item Since $S_{20}$ has genus $5^{+4}$ and $(A_4^\vee)(5)$ has genus $5^{+3}$, the direct sum $S_{20}\oplus B_5\oplus (A_4^\vee)(5)$ has genus $5^{-8}$, hence $S_{20}\oplus B_5\oplus (A_4^\vee)(5)\cong N_{5,4}$.
    \end{itemize}
    Thus in every case we obtain a primitive embedding.
\end{proof}

\subsection{non-Conway type}

Let $P$ be a Sylow $5$-group of the saturation of $G$. Assume that $\ell_5(L_{\langle g\rangle})=5$ for a nontrivial element $g\in P$. Then, by the proof of Theorem~\ref{thm:ssgeneral}, $P$ is cyclic of order $5$ and $\sigma=2$ or $3$. The coinvariant lattice $L_P$ is isomorphic to the lattice $N$ defined in \ref{subsec:Ndefinition} by Theorem~\ref{thm:unique20}.

The following argument is due to K.~Kikuta.

\begin{theorem}\label{thm:nonconwaytype}
    $G$ is cyclic of order $5$.
\end{theorem}
\begin{proof}
    We first show that the normalizer $N_G(P)$ coincides with $P$. 

    Any element $h\in N_G(P)$ preserves $L^P$. Since $L^P$ is a lattice of rank $2$ and $h$ fixes an ample class, the action of $h$ on $L^P$ has order at most $2$. Since the saturation of $P$ is $P$ itself by Theorem~\ref{thm:ssgeneral}~(2c), any element $h\in N_G(P)\setminus P$ acts as an involution on $L^P$. If $N_G(P)\neq P$, then $G$ has an involution $\iota$ that acts nontrivially on $L^P$. Since $\iota$ is a Nikulin involution, $\iota^*|_{L_P\otimes\complex}$ has eigenvalues $1^{13},(-1)^7$.
    
    Let $g$ be a generator of $P\cong C_5$.
    \begin{itemize}
        \item If $\iota$ commutes with $P$, then since $g^*|_{L_P\otimes\rational}$ has minimal polynomial $\Phi_5(T)$ and commutes with $\iota^*$, the $(-1)$-eigenspace $(L_P\otimes\rational)^-$ is a $\rational(\zeta_5)$-vector space. Hence its dimension is divisible by $4$, contradicting $\dim (L_P\otimes\rational)^-=7$.
        \item If $\iota$ acts on $P$ by inversion, write $L_P\otimes\complex=\bigoplus_{i=1}^4 V_i$, where $V_i$ is the $\zeta_5^i$-eigenspace of $g^*$. Then $\iota^*$ exchanges $V_1\leftrightarrow V_4$ and $V_2\leftrightarrow V_3$, so $\operatorname{Tr}(\iota^*|_{L_P})=0$, contradicting $\operatorname{Tr}(\iota^*|_{L_P})=6$.
    \end{itemize}
    Thus $N_G(P)=P$.

    Put $n=[G:P]$. There are $n$ Sylow $5$-subgroups, hence $4n$ elements of order $5$ in $G$. The remaining $n-1$ nontrivial elements have orders coprime to $5$ and have trace at most $6$ on $L$. Character averaging and the existence of an invariant ample class show
    \[
        1\leq\rank N^G\leq\frac{22-12n+6(n-1)}{5n}=\frac{16-6n}{5n},
    \]
    whence $n=1$.
\end{proof}

    By Proposition~\ref{prop:keum5}, the fixed locus $X^g$ must contain a genus $2$ curve. Therefore, the lattice $L^{\langle g\rangle}$ contains a vector of square norm $2$. Since both $L$ and $L_{\langle g\rangle}$ are $5$-elementary, $L^{\langle g\rangle}$ is also $5$-elementary by Lemma~\ref{lem:pelem}. Thus $L^{\langle g\rangle}\cong B_5$.
\begin{proposition}\label{prop:existencenonconway}
    There is one primitive embedding $N\hookrightarrow N_{5,3}$ and two primitive embeddings $N\hookrightarrow N_{5,2}$ up to conjugacy.
\end{proposition}
\begin{proof}
    Since $B_5\oplus N\cong N_{5,3}$, there is only one type of action of this kind on $X$ with Artin invariant $\sigma=3$ up to conjugation. On $K3$ surfaces with Artin invariant $\sigma=2$, there are essentially two types of the action since there are two ways of gluing $N$ and $B_5$ by Proposition~\ref{thm:orbit}.
\end{proof}

Summarizing this section, we have the following.

\begin{theorem}\label{thm:clss}
Let $X$ be a supersingular $K3$ surface over an algebraically
closed field of characteristic $5$, and let $G$ be a finite
subgroup of $\Aut_s(X)$ whose order is divisible by $5$.
Then exactly one of the following holds. (For the notation of groups, see \cite{hoehnmason2902016}.)
\begin{enumerate}
    \item The coinvariant lattice $\NS(X)_G$ embeds primitively into the negative definite Leech lattice, and one of the following holds.
    \begin{enumerate}
        \item The surface $X$ has Artin invariant $1$, and $G$ is isomorphic to a subgroup of $U_3(5)$ or $\Alt_8$ whose order is divisible by $5$ \cite[Theorem~1.2\,(3) and Corollary~1.3]{ohashischuettFiniteSymplecticAutomorphism2026}.
        \item The surface $X$ has Artin invariant $2$, and $G$ is isomorphic to a subgroup of $5^{1+2}_+{:}4$ or $\Alt_{3,5}$ whose order is divisible by $5$.
        \item The surface $X$ has Artin invariant $3$, and $G$ is isomorphic to a subgroup of $\Alt_5$ or $\operatorname{Hol}(5)$ whose order is divisible by $5$.
        \item The surface $X$ has Artin invariant $4$, and $G\cong C_5$ or $D_{10}$.
    \end{enumerate}
    \item The lattice $\NS(X)_G$ does not primitively embed into the negative definite Leech lattice, the surface $X$ has Artin invariant $2$ or $3$, and $G\cong C_5$.
\end{enumerate}
Conversely, every case listed above occurs.
\end{theorem}
\begin{proof}
    (1)(a) follows from \cite[Theorem 1.2]{ohashischuettFiniteSymplecticAutomorphism2026} and (b)-(d) is Proposition~\ref{prop:conwaytype}. (2) is shown in Theorem~\ref{thm:nonconwaytype}. The existence of the group actions is due to the crystalline Torelli theorem \ref{thm:crystallineTorelli}, Proposition~\ref{prop:existence} and Proposition~\ref{prop:existencenonconway}.
\end{proof}

\section{finite height case}\label{sec:finiteheight}

Let $l\neq 5$ be a prime. The $\integers_l$-lattice $\NS(X)\otimes\integers_l$ has a natural embedding into $H^2(X,\integers_l(1))$, which is also endowed with a $\integers_l$-lattice structure, defined by cup product. The orthogonal complement of $\NS(X)\otimes\integers_l$ in $H^2(X,\integers_l(1))$ is called the $l$-adic transcendental space and denoted by $T_l(X)$.

We say that an automorphism of order $5$ is of \emph{type}~(1), (2), (3), or (4) according to the corresponding case in Proposition~\ref{prop:keum5}.

\begin{lemma}\label{lem:actiononTl}
    Let $g$ be a symplectic automorphism of a $K3$ surface $X$. 
    \begin{enumerate}
        \item Suppose that $g$ has order $5$ and of type (1)--(3). Then, $T_l(X)^g=0$.
        \item If $g$ is tame, then $g$ acts trivially on $T_l(X)$. 
    \end{enumerate}
\end{lemma}
\begin{proof}
    Since the quotient surface $X/\langle g\rangle$ is rational, (1) follows from \cite[Proposition 2.2]{keumK3order2016}. Tame symplectic automorphisms trivially act on $T_l(X)$ by \cite[Lemma 2.4. (3)]{matsumotoDegenerationofk32023}.
\end{proof}

\begin{proposition}\label{prop:finheight}
    Let $X$ be a $K3$ surface with finite height and $G$ be a finite wild symplectic automorphism group of $G$. 
    \begin{enumerate}
        \item The height $h$ of $X$ is $1$, $4$ or $8$ and every Sylow $5$-subgroup of $G$ is cyclic of order $5$.
        \item Wild automorphisms of order $5$ in $G$ are not of type~(3). 
        \item Possible heights and Picard numbers for each type of wild automorphisms in $G$ are as follows:
        \begin{center}
        \begin{tabular}{c|c|c}
        Type &height & $\rho(X)$ \\
        \hline
        (1) genus $2$  & $4$ or $8$ & $\leq 14$     \\
        (2) $\mathrm{IV}$       & $4$ or $8$ & $\leq 14$      \\
        (2) $\mathrm{III}^*$    & $4$ & $\leq 14$   \\
        (4) two points & $1$ & $\leq 20$ 
        \end{tabular}
        \end{center}
        In particular, the quotient $X/P$ by a Sylow $5$-group is rational if $h=4$ or $8$ and a $K3$ surface if $h=1$.
    \end{enumerate}
\end{proposition}
\begin{proof}
    Let $g\in G$ be an element of order $5$.
    The eigenvalues of $g^*$ on $H^2_{\mathrm{et}}(X,\rational_l)$ are
    \[
        [g^*]=[1.(22-4m), (\zeta_5:4).m],\qquad 1\leq m\leq 5.
    \]

    In cases (1)--(3) of Proposition~\ref{prop:keum5}, $T_l(X)^g=0$ by Lemma~\ref{lem:actiononTl}, which gives
    \[
        \dim_{\rational_l} H^2_{\mathrm{et}}(X,\rational_l)^g=\rank\NS(X)^g.
    \]
    Let $D$ be the slope $<1$ part of $H^2_{\mathrm{cris}}(X/W)\otimes_W K$. We have $\dim_K D=h$, and $D$ is contained in the crystalline transcendental space $T_{\mathrm{cris}}(X) = (\NS(X)\otimes W)^\perp\otimes_W K$. Since the characteristic polynomial of any automorphism has integer coefficients which do not depend on the choice of cohomology, $\dim_K T_{\mathrm{cris}}(X)^g=\rank_{\integers_l} T_l(X)^g=0$. In particular we have $D^g=0$. Because the cyclotomic polynomial $\Phi_5(T)$ is irreducible of degree $4$ over $K$, it follows that $4\mid h$, and hence $h=4$ or $8$ and $\rho=22-4k$, $k\geq h/2$. 
    Since a singular fiber of type $\mathrm{III}^*$ contributes $7$ to the Picard number of $X$, the height of $X$ must be $4$ whenever $X$ has such a fiber.

    To show (2), Suppose for the sake of contradiction that $g$ is of type (3). By Corollary~\ref{cor:GtrivonW}, $G$ acts trivially on $H^2(X, W\mathcal{O}_X) \otimes_W K$. Since $X$ has finite height, there is a canonical $\langle g\rangle$-equivariant isomorphism $H^2(X, W\mathcal{O}_X) \otimes_W K \cong D$ by \cite[II, Corollaire~3.5]{illusieComplexeRhamWittCohomologie1979}. Hence $D^G = D \neq 0$, a contradiction.

    Let $P$ be a Sylow $5$-subgroup of $G$, and assume that $h=4n$ with $n\in\{1,2\}$. Every nontrivial element $g\in P$ has order $5$ and satisfies $D^g=0$. Averaging the trace over $P$, we obtain
    \[
        0=\dim_K D^P=\frac{4n-n(|P|-1)}{|P|}=\frac{5n}{|P|}-n,
    \]
    and hence $P\cong C_5$.

    Assume now that $h=1$. Every nontrivial element $g\in P$ has order $5$ and acts on $H^2_{\mathrm{et}}(X,\rational_l)$ with eigenvalues $[1.6, (\zeta_5:4).4]$. Therefore, we have
    \[
        \dim_{\rational_l}H^2_{\mathrm{et}}(X,\rational_l)^P=\frac{22+2(|P|-1)}{|P|}=2+\frac{20}{|P|},
    \]
    and it follows that $P\cong C_5$. The Picard number is less than or equal to $b_2-2h=20$.
\end{proof}

\subsection{Non-ordinary cases}

Let us assume $h=4$ or $8$ and classify wild symplectic group $G$ in each type.

\begin{proposition}\label{prop:type1}
    Suppose that $X$ has finite height and that every element of order $5$ in $G$ is of type~(1) in Proposition~\ref{prop:keum5}. Then the height $h$, the Picard number $\rho(X)$, and the isomorphism class of $G$ satisfy one of the following:
    \begin{center}
        \begin{tabular}{c|c|c}
        height & $\rho(X)$ & $G$ \\
        \hline
        $4$ & $2$, $6$ & $C_5$    \\
        $4$ & $10$, $14$ & $C_5$ or $C_{10}$ \\
        $8$ & $2$, $6$ & $C_5$    \\
        \end{tabular}
    \end{center}
\end{proposition}
\begin{proof}
    Let $H$ be the kernel of the action of $G$ on $T_l(X)$. 
    Since tame symplectic automorphisms trivially act on $T_l(X)$ by Lemma~\ref{lem:actiononTl} and wild automorphisms does not by the proof of Proposition~\ref{prop:finheight}, 
    $H$ is tame and $G/H$ is a cyclic group of order $5$. 

    The coinvariant lattice $\NS(X)_H$ has rank at most $21-2h$ and is isomorphic to the coinvariant lattice of $H$ in the Leech lattice, satisfying $\ell(\NS(X)_H)+\rank\NS(X)_H\leq 22$ \cite[Lemma~4.2]{wangzhengFiniteGroupsSymplectic2025}. For $h=8$, this bound is $5$, so $H=1$. For $h=4$, the bound is $13$, and consequently $H\cong 1$, $C_2$, $C_3$, or $C_2^2$. Since they have no automorphism of order $5$, we have $G=H\times P$ for a Sylow $5$-subgroup $P$ of $G$. We have the following possibilities:
    \begin{enumerate}
        \item $\rho(X)\leq 6$: $G\cong C_5$,
        \item $\rho(X)=10$: $G\cong C_5$ or $C_{10}$,
        \item $\rho(X)=14$: $G\cong C_5$, $C_{10}$, $C_{15}$ or $C_2^2\times C_5$.
    \end{enumerate}

    Suppose that $G=C_2^2\times C_5$ acts on $X$ symplectically, $g\in G$ be an order-$5$ element and $C\subset X^g$ be the curve of genus $2$. The linear system $|C|$ defines a double covering $X\to\projsp^2$. Since $G$ commutes with $g$, it preserves $C$. Moreover, the covering involution is non-symplectic, hence the map induces a faithful action of $G$ on $\projsp^2$. However, the group $\PGL(3,k)$ contains no subgroup isomorphic to $C_2^2\times C_5$, a contradiction.

    Suppose that $X$ admits an action of $C_{15}$. Following Keum \cite{keumK3order2016}, we may assume that $X$ is the double cover of $\projsp^2$ with coordinates $[x_0:x:y]$ branched along the sextic $F(x_0,x,y)=0$, where    
    \[
        F(x_0,x,y)=(y^5-yx^4)P_1(x_0,x)+P_6(x_0,x)
    \]
    with $P_i$ a homogeneous polynomial of degree $i$, and that $C_{15}$ is generated by a lift of
    \[
        \begin{pmatrix}
            \zeta_3 &0&0\\
            0&1&0\\
            0&2&1
        \end{pmatrix}\in\Aut(\projsp^2).
    \]
    Thus the action of $C_{15}$ cannot be symplectic.
\end{proof}

\begin{lemma}\label{lem:torsor}
    Let $X\to\projsp^1$ be a genus-1 fibration of a $K3$ surface, and let $J\to\projsp^1$ be its Jacobian fibration. Then $X$ and $J$ have the same height.
\end{lemma}
\begin{proof}
    By \cite[Proposition~2.1]{artinSupersingularK3Surfaces1974}, the formal Brauer groups of $X$ and $J$ are isomorphic, and hence $X$ and $J$ have the same height.
\end{proof}

\begin{lemma}\label{lem:preserveell}
    Let $X$ be a $K3$ surface of finite height with an automorphism $g$ of order $5$. If $g$ is of type (2), then $X$ has height $4$.
\end{lemma}
\begin{proof}
    Let $J$ be the Jacobian of $f\colon X\to\projsp^1$. By Lemma~\ref{lem:torsor} and the inequality $\rho(J)\leq 22-2h$, it suffices to assume $\rho(J)\leq 6$ and derive a contradiction.

    If the singular fiber preserved by $g$ is of type $\mathrm{III}^*$, then the claim follows from Proposition~\ref{prop:finheight}.
    Thus, we may assume that $g$ acts on $\projsp^1$ via $t\mapsto t+1$ and that the singular fiber preserved by $g$ is of type $\mathrm{IV}$.

    Let $\tilde{Y}\to\projsp^1$ be the relative minimal fibration of the minimal resolution of $X/\langle g\rangle$ induced by $f$. The singular fiber over $\infty$ has Euler number $8$. Since it is obtained by blowing up at a point in the curve in configuration of a type $\mathrm{IV}$ fiber, it is of type $\mathrm{IV}^*$ or $\mathrm{I}^*_2$.

    Since $g$ acts on $\mathbf{Pic}_{X/\projsp^1}^0$, it induces an automorphism $g_J$ on $J$ which defines an action of order $5$ on the base (cf. \cite{dolgachevkeumK3Symplectic112009}).
    The relative minimal fibration $J'$ of the minimal resolution of $J/\langle g_J\rangle$ is isomorphic to the Jacobian of $\tilde{Y}$. Since $\tilde{Y}$ is a rational elliptic surface, its Picard number is $10$. 

    If some finite fibre of $J'$ were reducible, its five preimages in $J$ would add at least $5$ to the rank of the trivial lattice, which implies $\rho(J)\ge 4+5=9>6$. Hence all finite fibres of $J'$ and of $J$ are irreducible, and $\operatorname{Triv}(J)= U\oplus A_2$. On $J'$ the only reducible fibre is $\mathrm{IV}^*$ or $\mathrm{I}_2^*$, with root lattice $E_6$ or $D_6$. Thus by the Shioda--Tate formula $\rank\operatorname{MWL}(J')=8-6=2$, and by \cite{oguisoshiodaMordellWeilLattice} $\operatorname{MWL}(J')\cong A_2^*$ or $A_1^{*\oplus 2}$. Pullback embeds $\operatorname{MWL}(J')$ into $\operatorname{MWL}(J)$ and multiplies the height pairing by $5$. The image is a copy of $A_2^*(5)$ of $\operatorname{disc}=25/3$, or $A_1^*(5)^{\oplus 2}$ of $\operatorname{disc}=25/4$. Hence $\rho(J)\geq 4+2=6$, so $\rho(J)=6$ and $\operatorname{rk}\operatorname{MWL}(J)=2$.

    Let $m$ be the index of the pullback of $\operatorname{MWL}(J')$ in $\operatorname{MWL}(J)$ and let $\tau = |\operatorname{MW}(J)_{\mathrm{tors}}|$. Shioda’s formula gives
    \[
        |\disc\NS(J)|=\frac{|\disc\operatorname{Triv}|\cdot\disc(\mathrm{MWL})}{\tau^2}=\frac{25}{m^2\tau^2}\,\text{ or }\, \frac{3\cdot 25}{4 m^2\tau^2}.
    \]
    This is an integer, so $m\tau\in\{1,5\}$ and $|\disc\NS(J)|\in\{1,25\}$. 

    Since $J$ has finite height, $H^2_{\mathrm{fl}}(J,\integers_5(1))$ is unimodular by Lemma~\ref{lem:H2flunimodular}. As the primitive embedding $\NS(J)\otimes\integers_5\hookrightarrow H^2_{\mathrm{fl}}(J,\integers_5(1))$ has full rank, it is an isomorphism, and hence $\NS(J)$ is $5$-unimodular. Consequently, $|\disc\NS(J)|=1$, which contradicts the fact that the signature of an even unimodular lattice is divisible by $8$.
\end{proof}

\begin{proposition}\label{prop:type2}
        Suppose that $X$ has finite height and that every element of order $5$ in $G$ is of type~(2) in Proposition~\ref{prop:keum5}. Then the possibilities for the type of the fixed locus, the height $h$, the Picard number $\rho(X)$, and the isomorphism class of $G$ are given in the following table:
\begin{center}
\begin{tabular}{c|c|c|c}
    Fixed locus & $h$ & $\rho(X)$ & $G$ \\
    \hline
    $\mathrm{IV}$    & $4$ & $6$, $10$ & $C_5$ \\
    $\mathrm{IV}$    & $4$ & $14$      & $C_5$, $C_{15}$ \\
    \hline
    $\mathrm{III}^*$ & $4$ & $10$      & $C_5$ \\
    $\mathrm{III}^*$ & $4$ & $14$      & $C_5$, $C_{10}$
\end{tabular}
\end{center}
Moreover, the singular fibers of the associated genus-1 fibration are of type $\mathrm{IV}+5\mathrm{I}_3+5\mathrm{I}_1$ when $G\cong C_{15}$, and of type $\mathrm{III}^*+5\mathrm{III}$ or $\mathrm{III}^*+5\mathrm{I}_1+5\mathrm{I}_2$ when $G\cong C_{10}$.
\end{proposition}
\begin{proof}
    Let $P = \langle g \rangle$ be a Sylow $5$-subgroup of $G$.
As in the proof of Proposition~\ref{prop:type1}, we have the following possibilities:
\begin{enumerate}
    \item $\rho(X)\leq 6$: $G\cong C_5$,
    \item $\rho(X)=10$: $G\cong C_5$ or $C_{10}$,
    \item $\rho(X)=14$: $G\cong C_5$, $C_{10}$, $C_{15}$ or $C_2^2\times C_5$.
\end{enumerate}
In each case, $P$ is normal in $G$, and hence $G$ preserves the genus-1 fibration.

By \cite{dolgachevkeumwildpcyclick32001}, the configuration of singular fibers is one of the following:
\begin{gather*}
    \mathrm{III}^*+5\mathrm{III},\, \mathrm{III}^*+5\mathrm{I}_1+5\mathrm{II},\, \mathrm{III}^*+5\mathrm{I}_1+5\mathrm{I}_2,\, \mathrm{III}^*+15\mathrm{I}_1, \\
    \mathrm{IV}+5\mathrm{IV},\, \mathrm{IV}+5\mathrm{I}_3+5\mathrm{I}_1,\, \mathrm{IV}+5\mathrm{III}+5\mathrm{I}_1,\, \mathrm{IV}+10\mathrm{II},\, \mathrm{IV}+5\mathrm{II}+5\mathrm{I}_2, \\
    \mathrm{IV}+5\mathrm{II}+10\mathrm{I}_1,\, \mathrm{IV}+5\mathrm{I}_2+10\mathrm{I}_1,\, \mathrm{IV}+20\mathrm{I}_1.
\end{gather*}

If a symplectic automorphism of order $n\in\{2,3\}$ acts trivially on the base $\projsp^1$, then it restricts to a translation of order $n$ on the smooth locus of each fiber.

The following table lists the possible numbers of fixed points of such automorphisms on each singular fiber type (a dash indicates that no such translation exists):
\begin{center}
    \begin{tabular}{c|c|c}
    Fiber type & Order $2$ & Order $3$ \\
    \hline
    $\mathrm{I}_1$   & $1$        & $1$ \\
    $\mathrm{I}_2$   & $2$ or $0$ & $2$ \\
    $\mathrm{I}_3$   & $3$        & $3$ or $0$ \\
    $\mathrm{II}$    & --         & -- \\
    $\mathrm{III}$   & $1$        & -- \\
    $\mathrm{IV}$    & --         & $1$ \\
    $\mathrm{III}^*$ & $3$        & --
    \end{tabular}
\end{center}

Suppose that $G\cong C_{10}$. Since $\Aut(\projsp^1)$ contains no element of order $10$ in characteristic $5$, the involution in $G$ acts trivially on the base. A symplectic involution has $8$ fixed points. By the table above, the singular fibers must be of type $\mathrm{III}^*+5\mathrm{III}$ or $\mathrm{III}^*+5\mathrm{I}_1+5\mathrm{I}_2$. In either case, the trivial lattice has rank $14$. Hence $\rho(X)=14$.

Suppose that $G\cong C_2^2\times C_5$. Since $C_{10}\subset G$, the singular fibers must be of type $\mathrm{III}^*+5\mathrm{III}$ or $\mathrm{III}^*+5\mathrm{I}_1+5\mathrm{I}_2$ and each involution in $G$ acts trivially on the base. However, The singular fibers of type $\mathrm{III}$ and $\mathrm{I}_1$ do not admit an action of $C_2^2$ such that each involution has only one fixed point. This contradicts the fact that a symplectic involution has exactly $8$ fixed points.

Suppose that $G\cong C_{15}$. Since $\Aut(\projsp^1)$ contains no element of order $15$ in characteristic $5$, an element of order $3$ in $G$ acts trivially on the base. It has $6$ fixed points, and by the table above, the singular fibers must be of type $\mathrm{IV}+5\mathrm{IV}$ or $\mathrm{IV}+5\mathrm{I}_3+5\mathrm{I}_1$. Thus $\rho(X)=14$. The former is excluded by Lemma~\ref{lem:6IV} below. 

In any case, $X$ has height $4$ by Lemma~\ref{lem:preserveell}.
\end{proof}

\begin{lemma}\label{lem:6IV}
    Let $X\to\projsp^1$ be a genus-1 fibration of a $K3$ surface with six singular fibers of type $\mathrm{IV}$. If $X$ admits an automorphism of order $5$ preserving the fibration and acting nontrivially on $\projsp^1$, then $X$ is supersingular.
\end{lemma}
\begin{proof}
    Let $f\colon X\to\projsp^1$ be the genus-1 fibration and let $g$ be the automorphism of order $5$. After a change of coordinate on $\projsp^1$, we may assume that $g$ acts on $\projsp^1$ by $t\mapsto t+1$ and that the six singular fibers lie over $t=0,1,\ldots,4,\infty$.

Let $\phi\colon J\to\projsp^1$ be the Jacobian fibration of $f$. By Lemma~\ref{lem:torsor}, it suffices to show that $J$ is supersingular. Note that $\phi$ and $f$ have singular fibers of
the same types. Let
\[
    y^2=x^3+A(t)x+B(t),\quad \deg A\leq 8,\, \deg B\leq 12,
\]
be a minimal Weierstrass equation of $J$.
Since the fibers over $t=0,1,\ldots,4$ are of type $\mathrm{IV}$,
we have $v(A)\geq 2$ and $v(B)=2$ at these points.
Hence $(t^5-t)^2$ divides both $A$ and $B$, and $A=0$ for degree
reasons. Similarly, the fiber of type $\mathrm{IV}$ at $\infty$
implies that $\deg B=10$. Therefore $B=c(t^5-t)^2$ for some
$c\in k^\times$, and after rescaling $x$ and $y$,
the surface $J$ is defined by
\[
    y^2=x^3+(t^5-t)^2.
\]

The zero section and the singular fibers already give $\rho(J)\geq 14$. Hence, by Proposition~\ref{prop:finheight}, it suffices to show that $J$ has a section of infinite order.

Consider the section
\[
    P=\left(t^4-1,\,(t^4-1)(t^2-2)\right).
\]
It meets the smooth fiber over $t=\sqrt{2}$ at the point $(3,0)$, which has order $2$. Thus, if $P$ were a torsion section, its order would be even, and $J$ would have a $2$-torsion section $(x(t),y(t))$. Such a section satisfies $y(t)=0$, and hence $x(t)^3=-(t^5-t)^2$ in $k(t)$. This is impossible. Therefore $P$ has infinite order, and $J$ is supersingular.
\end{proof}

\subsection{Examples in non-ordinary cases}

Before presenting explicit examples, we first collect simple criterions for showing that a $K3$ surface is not supersingular.

\begin{theorem}[\cite{nygaardHigherRhamWittComplexes1980} Theorem 2.1]\label{thm:criterionNygaard}
    Let $X$ be a supersingular $K3$ surface with Artin invariant $\sigma$ and $g : X\to X$ be an endomorphism. Then the endomorphism $g^*:H^2(\mathcal{O}_X)\to H^2(\mathcal{O}_X)$ is either zero or multiplication by a $p^\sigma+ 1$'st root of unity in $k$.
\end{theorem}

In particular, a $K3$ surface has finite height if it admits a purely non-symplectic automorphism of order which does not divide $p^\sigma+1$ for $\sigma=1,\ldots,10$.

\begin{theorem}[\cite{jangRemarksNonsymplecticAutomorphisms2014} Corollary 2.2]\label{thm:criterionJang}
    Let $k$ be an algebraically closed filed of odd characteristic $p$. $X$ is a $K3$ surface over $k$ equipped with an automorphism $\alpha\in\Aut(X)$ such that the order of the action on $H^0(X,\omega_X)$ is $N > 2$. We assume the rank of the N\'eron--Severi group of $X$ is at least $22-\phi(N)$. If $p^m \equiv -1\pmod N$ for any $m$ and the order of $p$ in $(\integers/N \integers)^*$ is $n$, $X$ is of height $n$.
\end{theorem}

\begin{example}
    Let $X$ be the minimal resolution of the double plane
    \[
        z^2 = (y^5-yx^4)x + x_0^4 x^2
    \]
    in $\projsp (1, 1, 1, 3)$. This is the surface of \cite[Example 9.5]{keumK3order2016} with $B_2 = 1$ and $B_6 = 0$.

    The branch quintic is smooth and meets $x = 0$ only at $[x_0:x,y]=[1,0,0]$ over which the double plane has a rational double point of type $A_9$. Hence $X$ is a $K3$ surface. 
    
    The automorphisms induced by $[x_0:x:y:z]\mapsto [x_0:x:x+y:z]$ and $[x_0:x:y:z]\mapsto [-x_0:x:y:-z]$ are commuting symplectic automorphisms of orders $5$ and $2$, respectively, and hence generate a symplectic cyclic group of order $10$. The automorphism induced by $[x_0:x:y:z]\mapsto [2x_0:x:y:z]$ is a purely non-symplectic automorphism of order $4$, hence $X$ is of finite height by Theorem~\ref{thm:criterionNygaard}. Proposition~\ref{prop:type1} implies that the height is $4$.
\end{example}

\begin{remark}
    In \cite[Example 9.5]{keumK3order2016}, Keum states that the surface
    \[
        z^2 = (y^5 yx^4)P_1(x_0, x) + P_6(x_0, x)
    \]
    with $(P_1, P_6)=(Ax_0, B_2x_0^4x^2 + B_6x^6)$, $A\in k^\times$, $B_2,B_6\in k$ has a non-rational double point, but this holds only when $B_2= 0$.
\end{remark}

\begin{example}
    Let $X$ be the minimal resolution of the double plane
    \[
        z^2 = (y^5- x^4y)x_0 + x_0^5x
    \]
    in $\projsp (1, 1, 1, 3)$. This is the surface of \cite[Example 9.5]{keumK3order2016} with $B_1 = 1$ and $B_5 = 0$. The branch quintic is smooth and meets $x_0 = 0$ transversely in five points. Thus $X$ is a $K3$ surface. The classes of the five exceptional curves and the pullback of a line span a lattice of rank $6$ in $\NS(X)$. The transformation
    \[
        [x_0:x:y:z]\mapsto [x_0:x:x+y:z]
    \]
    induces a symplectic automorphism of order $5$. The automorphism induced by
    \[
        [x_0 : x : y : z]\mapsto [\zeta_{32}^{26}x_0 : x : \zeta_{32}^8y : \zeta_{32}z]
    \]
    acts on the two-form by $\zeta_{32}$. Now $\rho(X)\geq 6 = 22 - \phi(32)$, no power of $5$ is $-1$ modulo $32$, and $5$ has multiplicative order $8$ modulo $32$. It follows from Proposition~\ref{thm:criterionJang} that $h(X) = 8$.
\end{example}

\begin{example}
    The following examples are due to Dolgachev and Keum~\cite[Examples 5.8]{dolgachevkeumwildpcyclick32001}.
    \begin{enumerate}
        \item Type $\mathrm{IV}$, $G=C_{15}$: The elliptic surface given by a Weierstrass equation
        \[
           y^2 = x^3 + (x + t^5 - t)^2
        \]
        has a singular fiber of type $\mathrm{IV}$ at $t =\infty$, $5$ fibers of type $\mathrm{I}_3$ at $t^5-t=0$ and $5$ fibers of type $\mathrm{I}_1$ at $t^5- t = 4/27$. An order $5$ automorphism $(x,y,t)\mapsto (x,y,t+1)$ and the $3$-torsion section $(0,t^5-t)$ generate a symplectic group of order $15$. We will show that it has height $4$ in Proposition~\ref{prop:exampleIVfinheight}
        \item Type $\mathrm{III}^*$, $G=C_{10}$: 
        \begin{enumerate}
            \item The elliptic surface given by a Weierstrass equation
        \[
            y^2=x^3+(t^5-t)x.
        \]
        has a singular fiber of type $\mathrm{III}^*$ at $t =\infty$ and $5$ fibers of type $\mathrm{III}$ at $t^5-t=0$. $(x,y,t)\mapsto (x,y,t+1)$ and the $2$-torsion section $(0,0)$ generate a group of order $10$. 
        \item The elliptic surface given by a Weierstrass equation
        \[
            y^2 = x^3 + x^2 + (t^5 - t)x
        \]
        has a singular fiber of type $\mathrm{IV}$ at $t =\infty$, $5$ fibers of type $\mathrm{I}_2$ at $t^5-t=0$ and $5$ fibers of type $\mathrm{I}_1$ at $t^5- t = 1/4$. $(x,y,t)\mapsto (x,y,t+1)$ and the $2$-torsion section $(0,0)$ generate a group of order $10$. 
        \end{enumerate}
        By Corollary~\ref{cor:noIIIstar}, These $K3$ surfaces with a fiber of type $\mathrm{III}^*$ has height $4$.

    \end{enumerate}

\end{example}

\begin{lemma}\label{lem:IV5I15I3}
    Let $X$ be a $K3$ surface and suppose that $X$ admits a symplectic automorphism of order $5$ such that it preserves an elliptic fibration $X\to\projsp^1$ with a section and singular fibers of type $\mathrm{IV}+5\mathrm{I}_3+5\mathrm{I}_1$ and its action on the base curve is of order $5$. Assume moreover there is a $3$-torsion section of the elliptic fibration. If moreover $X$ is supersingular, then $X$ has Artin invariant $1$.
\end{lemma}
\begin{proof}
    Let $f:X\to\projsp^1$ be the elliptic fibration with a section $O$. Suppose that $X$ is supersingular with Artin invariant $\sigma$. By Lemma~\ref{lem:torsor}, we may assume $f$ has a section. 
    
    Let $g$ be the order-$5$ automorphism $t\mapsto t+1$, $P$ be the $3$-torsion section and $G=\langle g, s\rangle$. Write $L=\NS(X)$. By the classification of finite wild symplectic automorphism groups, the saturation of $G$ is $\Alt_{3,5}$ since $U_3(5)$ does not contain an element of order $15$. Consequently, we have that $\sigma\leq 2$ and $\rank L^G=2$. 
    
    The invariant lattice $L^G$ must contain the fiber class and the sum of three section classes of $O$, $P$ and $2P$. They generate a sublattice of $L^G$ with Gram matrix
    \[
        \begin{pmatrix}
            0&3\\3&-6
        \end{pmatrix}.
    \]
    This rules out the case $\sigma=2$, as $\disc L_G = 3^2 5^2$ would then imply that the invariant lattice has discriminant divisible by $5$. Hence, $X$ must have Artin invariant $\sigma=1$.
\end{proof}

\begin{proposition}\label{prop:exampleIVfinheight}
    The elliptic $K3$ surface given by a Weierstrass equation
        \[
           y^2 = x^3 + (x + t^5 - t)^2
        \]
    has height $4$.
\end{proposition}
\begin{proof}
    Let $X\to\projsp^1_t$ denote the elliptic $K3$ surface with zero section $O$ and let $g$ be the order-$5$ automorphism $t\mapsto t+1$, $s$ be the translation by the $3$-torsion section $P$ and $G=\langle g, s\rangle$.

    Let $R\to\projsp^1_u$ be the relative minimal fibration of the resolution of $X/\langle g\rangle$, where $u=t^5-t$. We first show that $\mathrm{MW}(R)\cong\integers/3\integers$. Let $f:X\dashrightarrow R$ be the quotient map followed by the inverse map of the resolution and contraction of $(-1)$-curves. The singular fiber of $R$ over $u=\infty$ is of type $\mathrm{IV}^*$ or $\mathrm{I}^*_2$ as in Lemma~\ref{lem:preserveell}. It also has a singular fiber of type $\mathrm{I}_3$, hence we have $\rank\operatorname{Triv}(R)=10$ and $\rank\mathrm{MWL}(R)=0$. Since a rational elliptic surface has Picard number $10$, the index $[\Pic(R):\operatorname{Triv}(R)]$ is finite.  Moreover, the unimodularity of $\Pic(X)$ shows the singular fiber of $R$ over $u=\infty$ is of type $\mathrm{IV}^*$. By \cite{oguisoshiodaMordellWeilLattice}, we have $\mathrm{MW}(R)\cong\integers/3\integers$.

    By Lemma~\ref{lem:preserveell} and Lemma~\ref{lem:IV5I15I3}, it is enough to show the surface $X$ is not supersingular with Artin invariant $1$. 
    
    Suppose it is. Its trivial lattice $\operatorname{Triv}(X)$ is isomorphic to $U\oplus A_2^6$ and the Mordell--Weil lattice has rank $8$. From the classification of finite symplectic automorphism group, it follows that any finite symplectic group containing $G$ is isomorphic to a subgroup of $\Alt_8$ that has an element of order $15$. 

    Let $M=\operatorname{MWL}(X)$. Since the centralizer of the order $5$ automorphism in $\Alt_8$ is isomorphic to $C_{15}$, we have $|\operatorname{MW}(X)_{\mathrm{tors}}|=3$. The determinant formula yields
    \[
        |\det M|=\frac{|\det\NS(X)||\operatorname{MW}(X)_{\mathrm{tors}}|^2}{|\det\operatorname{Triv}(X)|}=\frac{5^2}{3^4}.
    \]

    Let $M_0$ be the sublattice of $M$ that consists of classes represented by sections that can be translated by a torsion section so as to meet the identity component at every reducible fibre. By Shioda's height formula, the lattice $M_0$, equipped with the height pairing, is an integral even lattice with minimal length $4$.

    Let $\Psi$ be the direct product of the $6$ groups of order $3$ consists of the components of each reducible fibers and let $c$ be the map from the set of sections of $X$ to $\Psi$ which sends a section to the components it intersects. Then, $\gamma:M\to \Psi/\langle c(P)\rangle$ is a group homomorphism with kernel $M_0$.

    Take a section $Q$ and let $T=1+g+g^2+g^3+g^4$. Since a representative of $T([Q])$ is $g$-invariant, it defines a section of $R$, and since $\rank\mathrm{MWL}(R)=0$, $T([Q])$ is a torsion. In particular, $T([Q])=0$ in $M$.

    We can naturally define the map $T$ on $\Psi$. From $T([P])=2[P]$, it follows that $T$ and $\gamma$ commute. Hence
    \[
        T(\gamma([Q]))=\gamma(T([Q]))=0,
    \]
    which shows that $\Imag\gamma$ is contained in the kernel of $T:\Psi/\langle c(P)\rangle\to \Psi/\langle c(P)\rangle$. Since $\Psi/\langle c(P)\rangle$ is a $\ff_3$ vector space of dimension $5$, the kernel of $T$ has order $3^4$. 

    Thus $[M:M_0]\leq 3^4$. Consequently $|\det M_0|\leq (3^4)^2(5^2/3^4)=3^45^2$. Hermite's inequality in dimension eight gives a nonzero vector of norm $\leq 2(3^45^2)^{1/8}<6$. Since the norm is given by $\langle Q,Q\rangle=4+2(Q.O)$ for a section $Q$ that meets the identity component at every reducible fibre, we obtain such a section $S$ that does not intersect the zero section $O$.

    Since $P$ is a torsion, we have $\langle P,S\rangle=0$. The height pairing theorem yields
    \[
        0=\langle P,S\rangle=2+(S.O)+(P.O)-(P.S)-\sum_{v\in\projsp^1}\operatorname{contr}_v(P,S)=2-(P.S),
    \]
    whence $(P.S)=2$

    Since $g$ preserves the section $P$, the closure of the image of $P$ of the map $f:X\dashrightarrow R$ is a torsion section of $R$. Let us denote the section by $P_R$. Similarly, we define an irreducible curve $S_R$ as the closure of the image of $S$ under $f$. Clearly $S_R\neq O_R$, the zero section of $R$. Since $S_R$ intersects the singular fiber of type $\mathrm{I}_3$ at the identity component, it is not $P_R$ or $-P_R$. By $\mathrm{MW}(R)\cong\integers/3\integers$, $S_R$ is not a torsion section and therefore is a $5$-section. We have
    \begin{equation}\label{eq:pullback}
        (P_R.S_R)=\frac{1}{5}\sum_{i\in\ff_5}(P.g^i S)=\frac{1}{5}\sum_{i\in\ff_5}(g^{-i}P.S)=(P.S)=2.
    \end{equation}

    Let $F_R$ be a fiber of $R$. Since the lattice $U=\langle [O_R],[F_R]\rangle\subset\Pic(X)$ is unimodular, $\Pic(X)$ is a direct sum of $U$ and its orthogonal complement. Thus there are integers $n,m$ such that $[P_R]=n[O_R]+m[F_R]+V$, where $V$ is a $\rational$-linear combination of the nonidentity components of reducible fibers. 
    By $(P_R.O_R)=1$ and $(P_R.F_R)=1$, we obtain $n=1$ and $m=2$. Thus
    \[
        (P_R.S_R)=(O_R.S_R)+2(F_R.S_R)\geq 10,
    \]
    which contradicts \eqref{eq:pullback}.
\end{proof}

\subsection{Ordinary case}

In this case $g$ is of type (4).

\begin{theorem}
    Let $X$ be an ordinary $K3$ surface over $k$, and let $G\subset\operatorname{Aut}_s(X)$ be a finite wild group of symplectic automorphisms. Then $G$ is isomorphic to a subgroup of one of the groups in Mukai's classification that does not contain $\operatorname{Hol}(5)$. Equivalently, $G$ is isomorphic to a subgroup of $M_{20}$ or $\Alt_6$.
\end{theorem}
\begin{proof}
    Let $X_{\mathrm{can}}$ be the canonical lift of $X$ over $W$. By \cite[Theorem~4.5]{srivastavaDerivedEquivalencesK32019}, every element $g\in G$ lifts to an automorphism $\tilde{g}$ of $X_{\mathrm{can}}$ and the lift $\tilde{g}$ is unique by \cite[Proposition 2.2]{lieblichmaulikNoteConeConjecture2019}. Thus $G$ lifts faithfully as a group of automorphisms of $X_{\mathrm{can}}$. 
    
    Each $\tilde{g}$ acts on $H^0(X_{\mathrm{can}}, \Omega^2_{X_{\mathrm{can}}/W})\cong W$ by a root of unity $u\in W^\times$ satisfying $u\equiv 1\pmod 5$. Since $W$ is unramified over $\integers_5$, the only such root of unity is $u=1$. Hence $G$ acts symplectically on the characteristic-$0$ $K3$ surface $(X_{\mathrm{can}})_{\bar K}$.

    By Mukai's classification, the wild group $G$ is isomorphic to a subgroup of $\Sym_5$, $\Alt_6$ or $M_{20}$. Moreover, since the specialization map $\NS((X_{\mathrm{can}})_{\bar K})\xrightarrow{\sim}\NS(X)$ is a $G$-equivariant isometry \cite[Proposition~1.8]{nygaardTateConjectureOrdinary1983}, the coinvariant lattice $\NS(X)_G$ is isometric to the coinvariant lattice of the symplectic $G$-action on the $K3$ lattice in characteristic $0$.

    Because $X$ is ordinary, $H^2_{\mathrm{fl}}(X,\integers_5(1))$ is a unimodular $\integers_5$-lattice of rank $20$ by Lemma~\ref{lem:H2flunimodular}. Since $\NS(X)_G\otimes\integers_5$ embeds primitively into $H^2_{\mathrm{fl}}(X,\integers_5(1))$, we obtain
    \begin{equation}\label{eq:5partofNS}
        \ell_5(\NS(X)_G)\leq \rank H^2_{\mathrm{fl}}(X,\integers_5(1))-\rank\NS(X)_G = 20-\rank\NS(X)_G.
    \end{equation}
    By Hashimoto's list of genera \cite[Table~10.2]{hashimotoFiniteSymplecticActions2012}, the coinvariant lattice for $\operatorname{Hol}(5)$ has rank $18$ and $\ell_5=3$, contradicting \eqref{eq:5partofNS}. Therefore, $G$ cannot contain a subgroup isomorphic to $\operatorname{Hol}(5)$.
\end{proof}

\begin{example}
    A singular ($\rho=20$) $K3$ surface over $\complex$ is defined over a number field. Let $F$ be a number field on which $X$ is defined, $\integers_F$ be its integer ring. If the discriminant of the transcendental lattice is prime to $5$, there is a prime ideal $\mathfrak{p}$ over $5$. Let $\mathcal{X}\to U$ be a smooth proper family of $K3$ surfaces over a non-empty open subset $U$ of $\Spec\integers_F$ such that the generic fiber is isomorphic to $X$. Suppose $\mathfrak{p}\in U$. Shimada \cite{shimadaTranscendentalLatticesSupersingular2008} shows that $X_{\mathfrak{p}}$ is not supersingular if the discriminant is a quadratic residue modulo $5$. 
    
    This proves that the surfaces 79c and 81c in the classification of Brandhorst--Hashimoto \cite{brandhorsthashimotoextension2021} are not supersingular in characteristic $5$. The actions of $\Alt_6$ and $M_{20}$ are defined on these surfaces. Since they are perfect, they act symplectically. The height is one in either case by the classification for $h>1$. 

\end{example}

\bibliographystyle{alpha}
\bibliography{K3symplectic5.bib}

\end{document}